%% file: 0_main.tex
\documentclass{amsart}

\input{Preamble}
\makeatletter
\renewcommand{\l@figure}{\@dottedtocline{1}{1.5em}{2.3em}}
\makeatother

\title[Drawings of framing lattices]{Drawings of framing lattices:\linebreak Planar cases, SB-labelings, and non-framing quotients}
\author{Lo{\"i}c LE MOGNE, Germain POULLOT}
\date{\today}

\AtEndDocument{\vfill
{\footnotesize%
\textsc{Université Paris-Saclay, CNRS, Laboratoire Interdisciplinaire des Sciences du Numérique, France} \\
Lo\"ic Le Mogne: \texttt{loic.lemogne@lisn.fr}

\textsc{Universität Osnabrück, Institut f\"ur Mathematik, Germany} \\
Germain Poullot: \texttt{germain.poullot@uni-osnabrueck.de} \\
}
}

\begin{document}

\begin{abstract}
Framing lattices generalize well-studied lattices, foremost among them are the Boolean lattices, the (grid-, $s$-, alt-$\nu$-, and cross-)Tamari lattices, and the ($s$-)weak orders on permutations.
We continue the work initiated by von Bell and Ceballos by exploring further the properties of framing lattices.
We present a combinatorial description of framing lattices of planar framed digraphs, and we prove that framing lattices are SB-lattices.
Finally, we disprove a conjecture of von Bell and Ceballos: not all quotients of a framing lattice are framing lattices.

Perhaps more importantly, we attempt at reformulate the polygonality of framing lattices in a more combinatorially expressive fashion.
Above all, we have adorned our paper with numerous figures in hope of convincing the reader that framing lattices are better understood via drawings.
\vspace{-1.2cm}
\end{abstract}

\maketitle

\tableofcontents
\vspace{-1.2cm}

\listoffigures

\input{1_Introduction}

\input{2_Preliminaries}

%

%

%
\printbibliography

\end{document}

%% file: Preamble.tex
\usepackage[T1]{fontenc}
\usepackage{enumerate, amsmath, amsfonts, amssymb, amsthm, dsfont, mathrsfs, wasysym, graphics, graphicx, xcolor, url, hyperref, hypcap, xargs, multicol, pdflscape, multirow, hvfloat, array, ae, aecompl, pifont, mathtools, a4wide, float, blkarray, overpic, nicefrac, stmaryrd, anyfontsize, yfonts, array, tabularx}
\usepackage{CJKutf8}
\usepackage{xargs, bbm, enumerate, paralist}
\usepackage[shortlabels, inline]{enumitem}
\usepackage{pdflscape}
\usepackage[noabbrev,capitalise]{cleveref}
\usepackage[normalem]{ulem}
\usepackage{marginnote}
\usepackage{animate}

\usepackage[
    backend=biber,
    style=alphabetic,
    maxalphanames=20,
    maxbibnames=99,
    doi=false,
    url=false,
    eprint=false,
    isbn=false
]{biblatex}

\AtEveryBibitem{%
    \clearfield{note}%
    \clearfield{issn}%
}

\hypersetup{colorlinks=true, citecolor=darkblue, linkcolor=darkblue}
\usepackage[all]{xy}
\usepackage{tikz}
\usepackage{tikz-cd}
\usetikzlibrary{trees, decorations, decorations.pathmorphing, decorations.markings, decorations.shapes, shapes, arrows, matrix, calc, fit, intersections, patterns, angles}
\graphicspath{{figures/}{figures/diagonals/}{figures/walks/}{figures/tubes/}{figures/blocks/}}
\makeatletter\def\input@path{{figures/}}\makeatother
\usepackage{caption}
\usepackage[export]{adjustbox}

\usepackage{paralist}
\usepackage{shuffle}

\newtheorem{thmUniv}{Theorem}

\newtheorem{theorem}{Theorem}[section]
\newtheorem{corollary}[theorem]{Corollary}
\newtheorem{proposition}[theorem]{Proposition}
\newtheorem{lemma}[theorem]{Lemma}

\newtheorem*{theorem*}{Theorem}%

\theoremstyle{definition}
\newtheorem{definition}[theorem]{Definition}
\newtheorem{example}[theorem]{Example}
\newtheorem{remark}[theorem]{Remark}
\newtheorem{question}[theorem]{Question}

\crefname{equation}{Equation}{Equations}

\AddToHook{env/theorem/begin}{\crefalias{section}{theorem}}
\AddToHook{env/proposition/begin}{\crefalias{theorem}{proposition}}
\AddToHook{env/corollary/begin}{\crefalias{theorem}{corollary}}
\AddToHook{env/lemma/begin}{\crefalias{theorem}{lemma}}
\AddToHook{env/conjecture/begin}{\crefalias{theorem}{conjecture}}
\AddToHook{env/definition/begin}{\crefalias{theorem}{definition}}
\AddToHook{env/example/begin}{\crefalias{theorem}{example}}
\AddToHook{env/remark/begin}{\crefalias{theorem}{remark}}
\AddToHook{env/observation/begin}{\crefalias{theorem}{observation}}
\AddToHook{env/question/begin}{\crefalias{theorem}{question}}
\AddToHook{env/notation/begin}{\crefalias{theorem}{notation}}
\AddToHook{env/assumption/begin}{\crefalias{theorem}{assumption}}
\AddToHook{env/convention/begin}{\crefalias{theorem}{convention}}

\crefname{thmUniv}{Theorem}{Theorems}

\newcommand{\R}{\mathbb{R}} %
\newcommand{\Z}{\mathbb{Z}} %

\renewcommand{\c}[1]{{\mathcal{#1}}} %
\renewcommand{\b}[1]{{\boldsymbol{#1}}} %
\newcommand{\scr}[1]{{\mathscr{#1}}} %

\renewcommand{\emptyset}{\varnothing} %
\renewcommand{\epsilon}{\varepsilon} %

\newcommand{\ssm}{\smallsetminus} %
\newcommand{\one}{{1\!\!1}} %
\newcommandx{\ones}[1][1=n]{\one_{#1}} %
\newcommand{\eqdef}{:=}%
\DeclareMathOperator{\In}{In} %
\DeclareMathOperator{\Out}{Out} %
\DeclareMathOperator{\oruga}{Oruga} %
\DeclareMathOperator{\inv}{inv} %
\DeclareMathOperator{\Left}{left} %

\newcommand{\LeftFirstOrdering}{\tau_{\Left}}

\newcommand{\tin}{{\In}}
\newcommand{\tout}{{\Out}}
\newcommand{\ie}{\textit{i.e.}~} %
\newcommand{\eg}{\textit{e.g.}~} %
\newcommand{\aka}{\textit{a.k.a.}~} %
\definecolor{darkblue}{rgb}{0,0,0.7} %
\definecolor{green}{RGB}{57,181,74} %
\definecolor{violet}{RGB}{147,39,143} %
\newcommand{\darkblue}{\color{darkblue}} %
\newcommand{\defn}[1]{\textsl{\darkblue #1}} %
\newcommand{\mathdefn}[1]{{\darkblue #1}} %
\makeatletter
\def\part{\@startsection{part}{1}%
\z@{.7\linespacing\@plus\linespacing}{.8\linespacing}%
{\LARGE\sffamily\centering}}
\makeatother

\renewcommand{\preceq}{\preccurlyeq}

\newcommand{\less}{\vartriangleleft} %
\newcommand{\lesseq}{\trianglelefteq} %
\renewcommand{\lessdot}
{\mathbin{\vartriangleleft\hspace{-7pt}\cdot\,}} %
\newcommand{\more}{\vartriangleright} %
\newcommandx{\restrG}[2][1=\mu,2=G]{{#2}\left|_{#1}\right.}
\newcommandx{\contrG}[2][1=\mu,2=G]{{#2}\left/_{#1}\right.}

\newcommand{\polytope}[1]{\mathsf{#1}}
\newcommand{\polytopeP}{\mathsf{P}}
\newcommand\pol[1][P]{\polytope{#1}}
\newcommand{\FlowPol}[1][D]{\pol[{Flow}]_{#1}}
\newcommand{\polytopeQ}{\mathsf{Q}}

\newcommandx{\PivotPolytope}[2][1=d,2=\t]{\polytope{\Pi}_{#2}^{#1}}
\newcommandx{\PP}{\polytope{\Pi}}

\newcommandx{\HypSimpl}[2][1=n,2=k]{\polytope{\Delta}(#1,#2)}

\newcommandx{\MPP}[2][1=\polytopeP,2=\b c]{\polytope{M}_{#2}(#1)}
\newcommandx{\MPPHypSimpl}[2][1=n,2=k]{\polytope{M}(#1,#2)}

\newcommandx{\ZG}[1][1=G]{\mathsf{Z}_{#1}}

\newcommandx{\Asso}[2][1=n,2={}]{\mathsf{Asso}^{#2}(#1)} %
\newcommandx{\dZono}[1][1=\b{h}]{\mathsf{D}_{#1}} %
\newcommandx{\Fan}[1][1=F]{\mathcal{#1}} %
\newcommandx{\nestedFan}[1][1=\quiver]{\mathcal{F}(#1)} %

\newcommandx{\ray}[1][1=r]{\b{#1}} %
\newcommandx{\rays}[1][1=R]{\b{#1}} %
\newcommandx{\Perm}[1][1=n]{\polytope{Perm}_{#1}}

\newcommandx{\gArr}[1][1=G]{\mathcal{A}_{#1}} %
\newcommandx{\gFan}[1][1=G]{\Fan_{#1}} %
\newcommandx{\gFanO}[1][1=G]{\widehat{\Fan}_{#1}} %
\newcommandx{\cc}[1][1=G]{\mathbb{K}_{#1}} %

\newcommandx{\braid}[1][1=n]{\mathcal{B}_{#1}} %
\newcommandx{\sbraid}[1][1=n]{\widehat{\mathcal{B}}_{#1}} %

\newcommandx{\coefficient}[3][1={\b{s}}, 2=\b{r}, 3=\b{r}']{\alpha_{#2,#3}(#1)} %
\newcommandx{\virtualPolytopes}[1][1=d]{\mathbb{V}^{#1}} %
\newcommandx{\VDP}[1][1=n]{\mathbb{VDP}^{#1}} %
\newcommandx{\CVDP}[1][1=n]{\overrightarrow{\mathbb{VDP}}^{#1}} %
\newcommand{\VD}[1][1=n]{\mathbb{VD}} %
\newcommandx{\opcone}[1][1={\mu,\omega}]{\polytope{C}_{#1}}
\newcommandx{\orcone}[1][1={\omega}]{\polytope{C}_{#1}}

\newcommandx{\graphG}[1][1=G]{#1} %
\newcommandx{\hypergraph}[1][1=H]{\graphG[#1]} %
\newcommandx{\tube}[1][1=t]{\mathsf{#1}} %
\newcommandx{\tubes}[1][1=\graphG]{\building#1} %
\newcommandx{\tubing}[1][1=T]{\mathsf{#1}} %
\newcommand{\building}{\mathcal{B}} %
\newcommandx{\nested}[1][1=N]{\mathcal{#1}} %

\newcommandx{\enhancedStep}[3][1=i, 2=j, 3=a]{#1 \xrightarrow{#3} #2}
\newcommandx{\step}[2][1=i, 2=j]{#1 \rightarrow #2}
\newcommandx{\enhancedStepx}[3][1=x, 2=y, 3=z]{#1 \xrightarrow{#3} #2}
\newcommandx{\enhancedStepZ}[3][1=x, 2=y, 3=Z]{#1 \xrightarrow{#3} #2}

\renewcommand\t{\b t}%

\newcommandx{\framinglattice}[2][1 = D, 2 = \c F]{\scr L(#1, #2)}
\newcommandx{\brick}[2][1 = \b C_1, 2 = \b C_2]{#1 \dag #2}

\newcommandx{\Fpolytope}[3][1=d,2=A,3=\b t]{\polytopeP_{#1}^f\left(#2,#3 \right)}
\newcommandx{\Bpolytope}[3][1=d,2=A,3=\b t]{\polytopeP_{#1}^b \left(#2,#3 \right)}

\newcommandx{\FibPol}[3][1=\polytopeP,2=\polytopeQ,3=\pi]{\polytope{\Sigma}_{#3}(#1,#2)}

\newcommandx{\FibPolCyc}[2][1=d,2=\t]{\polytope{\Sigma}^{#1}_{2}(#2)}
\newcommandx{\PolProj}[3][1=\polytopeP,2=\polytopeQ,3=\pi]{#3~:~#1\to #2}

\newcommandx{\HOmega}[3][1=\kappa,2=\t,3=d]{\Omega_{\kappa}^d(\t)}
\newcommandx{\rHOmega}[3][1=\kappa,2=\t,3=d]{\overline{\Omega}_{\kappa}^d(\t)}
\newcommandx{\Ppolytope}[3][1=d,2=T,3=\t]{\polytopeQ^+_{#1}(#2,#3)}
\newcommandx{\Npolytope}[3][1=d,2=T,3=\t]{\polytopeQ^-_{#1}(#2,#3)}

\newcommandx{\gVdM}[3][1=n,2=k,3=\b \lambda]{\text{VdM}_{#1,#2}(#3)}
\newcommandx{\VdM}[2][1=n,2=\b\lambda]{\text{VdM}_{#1}(#2)}

\usepackage{todonotes}

\newcommandx{\ija}[3][1=i, 2=j, 3=\alpha]{#1 #3 #2}
\newcommandx{\klb}[3][1=k, 2=\ell, 3=\beta]{#1 #3 #2}
\newcommandx{\jia}[3][1=j, 2=i, 3=\alpha]{#1 #3 #2}
\newcommandx{\kib}[3][1=k, 2=i, 3=\beta]{#1 #3 #2}

\newcommand{\precdot}{%
  \mathrel{%
    \ooalign{%
      $\prec$\cr
      \hidewidth\hskip0.66em$\cdot$\hidewidth\cr
    }}}
\newcommand{\succdot}{%
  \mathrel{%
    \ooalign{%
      $\succ$\cr
      \hidewidth\hskip-0.66em$\cdot$\hidewidth\cr
    }}}
\newcommand{\ldot}{%
  \mathrel{%
    \ooalign{%
      $<$\cr
      \hidewidth\hskip0.4em$\cdot$\hidewidth\cr
    }}}

%% file: 1_Introduction.tex
\section*{On the use of AI}

The only use we made of AI-powered tools, namely ChatGPT with GPT-6, for this article was to correct the English mistakes (grammar, spelling, etc.; we did not change our wording nor our writing style with it) and to check whether the articles we cite have been published since we started writing this manuscript.
We implemented, as humans, framing lattices in SageMath \cite{Sage}, and conducted no computations relying on AI.
All drawings were made, as humans, using TikZ.

\section*{Acknowledgments}

Most of this article is part of Le Mogne's PhD thesis \cite{LoicThese}.

We deeply thank Cesar Ceballos and Matias von Bell for introducing us to the subject thoroughly during the PAGCAP session of May 2024 in Strobl, and in FPSAC 2024 in Bochum.
We are also grateful to all the PAGCAP members,
especially Viviane Pons, who directed us towards Lacina's article on SB-labelings,
Vincent Pilaud, with whom we had many insightful discussions about the realizability of framing lattices as the $1$-skeleta of polyhedral complexes,
Sergio Alejandro Fernandez de soto Guerrero, whose questions made us start coding framing lattices on SageMath,
and Clément Chenevière, who relentlessly helped us to deepen our understanding of bricks and intervals of framing lattices.

Furthermore, we want to express our gratitude to Jonah Berggren and Martha Yip for sharing their thoughts and progress regarding framing lattices and DKK triangulations of flow polytopes.
We thank William Dugan and Kolja Knauer for the useful conversations on this article in October 2026.
We also acknowledge the thorough re-reading that Alejandro Morales and \'Eric Fusy did of Le Mogne's PhD thesis:
the corrections they suggested helped us improve the present article.

Finally, our gratitude goes to Eva Philippe and Daniel Tamayo Jiménez who, several times, presented us their works on the embodiment of $s$-weak orders as framing lattices, thereby convincing us that the topic is of utmost interest.

\section{Introduction}

The goal of this article is to illustrate, explain and give examples and counter-examples.
We hope to make the readers more comfortable with the notions relative to framing lattices.
Our motivation stems from the articles of von Bell and Ceballos \cite{CeballosVonBell-FramingLattice} on framing lattices, and Lacina \cite{Lacina2022-SBlabelingSWeakOrder} on SB-labeling of $s$-weak orders and $s$-Tamari lattices.
However, in an era when mathematics is more and more AI-supported, we also want to put the emphasis on drawing-driven ideas, proofs taking root in simpler cases, results one gets at once if one has the right point of view, and building a deeper understanding of a technical construction.

To this end, after presenting the preliminaries in \Cref{sec:Prelim}, we detail in \Cref{sec:Planar} the combinatorics of framing lattices for planar graphs which, from our point of view, is the best playground to build intuitions and insights.
Then, we prove in \Cref{sec:SB} that framing lattices are always SB-lattices by expliciting an SB-labeling, extending the work of Lacina \cite{Lacina2022-SBlabelingSWeakOrder} on SB-labeling of $s$-weak orders and $s$-Tamari lattices.
We conclude in \Cref{sec:NonFramingQuotient} by designing a lattice quotient of a framing lattice (namely a weak order) which is not itself a framing lattice, answering Question 1.6.1 of \cite{CeballosVonBell-FramingLattice}.
To achieve this, our main tool, namely \Cref{thm:Square,thm:Pentagon,thm:Hexagon}, is a reformulation of the theorem of polygonality of framing lattices stated by von Bell and Ceballos:
we do not prove them anew but give a presentation which puts forth their combinatorial expressiveness.

\medskip

Framing lattices can be seen in (at least) two fashions, a geometric one and a combinatorial one.
Their story started on the geometric side, where they arise in considering (oriented) dual graphs of DKK triangulations of flow polytopes:
Indeed, for a directed graph $D = (V, E)$ without directed cycles (loopless, but possibly with multi-arcs), its \defn{(unit) flow polytope} $\mathdefn{\FlowPol} \subseteq \R^E$ is the set of all unit flows on $D$, \ie the convex hull of the indicator vectors of its maximal directed paths.
They encode flows with total incoming flow $1$ at the sources of $D$ and total outgoing flow $-1$ at the sinks of $D$, and are well-studied objects in toric geometry \cite{Hille2003}, algebraic combinatorics \cite{MeszarosMoralesRhoades2017}, representation theory \cite{BaldoniVergne2008}, and gentle algebras \cite{BerggrenSerhiyenko2024,vonBellBraunETC2024}, among others.
Danilov, Karzanov and Koshevoy \cite{DKK2012--CoherentFansSpaceOfFlows} designed a method constructing unimodular, regular and flag triangulations of a flow polytope $\FlowPol$ for each framing of $D$, called a \defn{DKK triangulation} of $\FlowPol$.
Such \defn{framing} is the data, at each node of $D$, of a total order between its incoming arcs, and a total order between its outgoing arcs.
Later on, von Bell and Ceballos \cite{CeballosVonBell-FramingLattice} studied the dual graphs of DKK triangulations in depth.
They showed that one can combinatorially interpret each simplex of such triangulation, and understand the adjacency between them:
this, moreover, yields a natural orientation of this adjacency relation, hence it derives a poset from the dual graph of a DKK triangulation.
Not only did von Bell and Ceballos prove that these posets have numerous agreeable properties, showing that they are semidistributive, congruence uniform, and polygonal lattices;
but they also showcased many well-studied lattices which are framing lattices, \eg the Boolean lattices, the Tamari lattices, the weak orders on permutations, and beyond: the type-$A$ Cambrian lattices, the Grassmann and grid-Tamari lattices, the alt-$\nu$-Tamari and cross-Tamari lattices, the permutree lattices, and the $\tau$-tilting posets of some gentle algebras.

In the making of their theory, von Bell and Ceballos explained how to construct the framing lattice associated to a directed graph and one of its framing, without relying on its geometric interpretation, but rather staying in the combinatorial world all the way through.
In our paper, we walk this path.
We will briefly mention the geometric setting when relevant without introducing it in detail, but always base our understanding on graphs, paths, simplicial complexes, drawings...

Although we understood the core of the theory of framing lattices thanks to our interactions with the authors of \cite{CeballosVonBell-FramingLattice}, its richness extends much further.
The subject was first introduced to us by E. Philippe and D. Tamayo Jiménez who proved with Gonz\'alez D'Le\'on, Morales and Yip \cite{DLeonMoralesPhilippeTamayoYip2024-RealizationSPermutahedron} that one can realize as framing lattices the $s$-weak orders that Ceballos and Pons introduced \cite{CeballosPons2020--sWeakOrderAndSPermutahedra,CeballosPons2024--sWeakOrderI,CeballosPons2024--sWeakOrderII}.
This work was since been given a more quotient-friendly version by Philippe and Pilaud \cite{PilaudPhilippe2024--GeometricRealizationsSWeakOrder}.
Furthermore, several specific instances of framing lattices appeared in the literature, for example Brunner and Hanusa \cite{BrunnerHanusa2024TriangulationFlowPolytopeZigZag} studied framing lattices of zigzag graphs,
while von Bell, Gonz\'ales D'L\'eon, Mayorga Cetina and Yip
\cite{vonBellGonzalesDLeonMayorgaCetina2023-UnifyingFramework} discussed $\nu$-Tamari lattice and Young's lattices,
and Benedetti, Gonz\'ales D'L\'eon, Hanusa, Harris, Khare, Morales and Yip \cite{BenedettiGonzalesDLeonHanusaHarrisKhareMorales2019-CombinatorialModelFlowPolytopes} gathered many examples of combinatorially relevant flow polytopes like the one of the Pitman--Stanley graph or of the caracol graph (see \Cref{sfig:Caracol}).
This story line was, at the time, focused on computing the volumes of flow polytopes and exploring their Ehrhart-theoretic aspects \cite{MeszarosMorales2019-VolumeEhrhartFlowPolytopes}, or unraveling their connections with other parts of polytope theory such as order polytopes \cite{MeszarosMoralesStricker-FlowPolytopesOderPolytopes}, which laid the enumerative foundations for framing lattices.
Last but not least, this very year does not fall short of exciting discoveries on framing lattices since Berggren \cite{Berggren2026-FramingPosets} preceded us in putting in the spotlight framing triangulations of planar framed graphs,
and, jointly with Chenevière \cite{BerggrenCheneviere2026-ExtendedAbstractCanonicalJoinComplexFramingLattices}, coined a neat description of the canonical join complex of framing lattices in order to understand linear intervals of framing lattices, and finally, Fernandez de soto Guerrero, Ceballos and von Bell \cite{GuerreroCeballosvonBell2026-framingtopes} realized framing lattices as polyhedral complexes.

\medskip

Besides the reformulation of the results of Ceballos and von Bell on polygonality of the framing lattices, namely \Cref{thm:Square,thm:Pentagon,thm:Hexagon}, our first main contribution in this paper is:

\begin{thmUniv}
[{\Cref{thm:Planar:framinglatticeIsLinearExtPoset}}]\label{thmA}
For a planar framed directed graph $(D, \c F)$, its framing lattice $\framinglattice$ is isomorphic (as a lattice) to the poset of linear extensions of its poset of bubbles (defined in \Cref{def:PosetBubbles}).
The lattice isomorphism is explicitly given in \Cref{prop:Planar:CliquesAreLinearExt}.
\end{thmUniv}

Building on \Cref{thmA}, we construct a SB-labeling for framing lattices of planar framed directed graphs, in the sense of 
\cite[Definition 3.4]{HershMeszaros2017-SBlabeling}, which implies that their intervals are homotopy equivalent to balls or spheres, and allows us to make explicit the value of the M\"obius function of such framing lattice (see \cite[Theorem~3.7]{HershMeszaros2017-SBlabeling}).
We then take inspiration from this SB-labeling to describe one for the framing lattices of any framed directed graph, leading to:

\begin{thmUniv}[{\Cref{cor:MainSBlabeling}}]\label{thmB}
Framing lattices are SB-lattices.
\end{thmUniv}

Finally, we answer \cite[Question~1.6.1]{CeballosVonBell-FramingLattice} negatively.

\begin{thmUniv}[{\Cref{cor:NonFramingQuotient}}]\label{thmC}
There exists a lattice quotient of the framing lattice $\mathfrak{S}_4 = \framinglattice[\oruga_3]$ which is not a framing lattice.
An example of such a quotient is drawn in \Cref{fig:S4_non_framing_quotient} (right).
\end{thmUniv}

The proof of \Cref{thmC} relies on our reformulation of the polygonality of framing lattices in \Cref{thm:Square,thm:Pentagon,thm:Hexagon}:
Thanks to it, we can, given a starting sub-poset in a framing lattice $\framinglattice$, deduce the existence of a corresponding sub-graph in the directed graph~$D$.
In return, the existence of this sub-graph induces the existence of a motive inside the framing lattice $\framinglattice$.
In the case at stake, the quotient depicted in \Cref{fig:S4_non_framing_quotient} (right) contains a starting sub-poset but is too small to contain the induced motive, hence it fails to be a framing lattice.

%% file: 2_Preliminaries.tex
\section{Preliminaries}\label{sec:Prelim}

Readers familiar with framing lattices, \ie the one who has thoroughly read Ceballos and von Bell \cite{CeballosVonBell-FramingLattice} or Berggren and Chenevière \cite{BerggrenCheneviere2026-ExtendedAbstractCanonicalJoinComplexFramingLattices}, is invited to skip most of the following preliminaries.
He or she only needs to (re)understand the notions of corners and bricks (third paragraph of \Cref{ssec:Prelim:FramingLattices}), and may then jump to \Cref{thm:Square,thm:Pentagon,thm:Hexagon}.

We do not provide here a novel introduction to framing lattices nor a completely extensive one and we refer to \cite{CeballosVonBell-FramingLattice} for all the proofs.
We rather aim to gather the necessary material in one place, making the notations clear, and setting the scene for the upcoming drawings.
The main examples will be discussed in \Cref{sec:Planar} to which the reader shall refer  to if he or she want to build a more friendly understanding.

\subsection{Digraphs, their framings and how to draw them}

As per usual, we denote $\mathdefn{[n]} \eqdef \{1, \dots, n\}$.

\begin{figure}[h]
    \centering
    \includegraphics[width=0.99\linewidth]{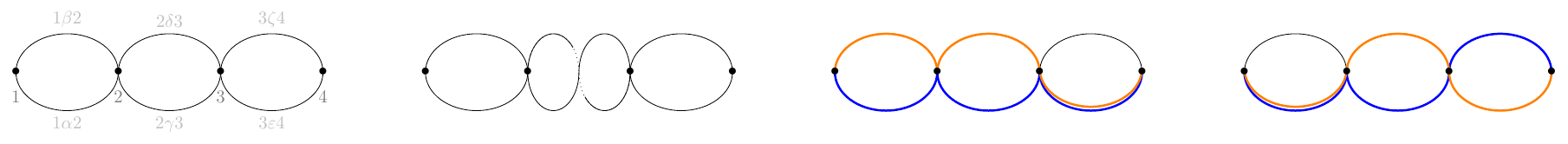}
    \caption[Two routes whose coherence depends on the chosen framing]{
    (Leftmost and middle-left) The digraph $\oruga_3$ drawn in two different drawing-induced framing..
    By convention, directed graphs $D = (V, E)$ are drawn oriented from left to right, and an arc incoming (resp. outgoing) at a node $i\in V$ is smaller in the framing than another one if the first is lower than the second in the drawing, locally around node $i$.
    (Middle-right) Two coherent routes \textcolor{blue}{blue} and \textcolor{orange}{orange}.
    (Rightmost) Two incoherent routes \textcolor{blue}{blue} and \textcolor{orange}{orange}.}
    \label{fig:Oruga3}
\end{figure}

A \defn{directed graph}, or \defn{digraph} $\mathdefn{D} \eqdef (V, E)$ is a set of \defn{nodes} $V$ endowed with a collection of \defn{arcs} $E = \bigl((i_1, j_1, \alpha_1), \dots, (i_m, j_m, \alpha_m)\bigr)$ where $i_p, j_p \in V$ with $i_p \ne j_p$ for all $p\in [m]$, and $\alpha_p\in \Z$ with $\alpha_p\ne\alpha_q$ for $p\ne q$.
We abuse notation and denote $\mathdefn{\ija}\in E$ instead of $(i, j, \alpha)\in E$, and denote $\mathdefn{ij}\in E$ to indicate that there exists $\alpha\in \Z$ with $\ija\in E$.
Note that it is allowed that $(i, j) = (k, \ell)$ for $\ija, \klb\in E$ with $\alpha\ne\beta$.
For example, the digraph of \Cref{fig:Oruga3} is four times the same, namely $\oruga_3$:
it has four nodes $V = \{1, 2, 3, 4\}$, six arcs $E = \{1\alpha2, 1\beta2, 2\gamma3, 2\delta3, 3\varepsilon4, 3\zeta4\}$ with $\alpha = 1$, $\beta = 2$, $\dots$, $\zeta = 6$.

A directed graph $D = (V, E)$ is \defn{acyclic} if it contains no cycle, that is if there is no $i_1, \dots, i_r\in V$ such that $i_pi_{p+1} \in E$ for all $p\in [r-1]$ and $i_ri_1\in E$.
Note that, for an acyclic directed graph, if there exist several arcs $\ija, \klb\in E$ with $\{i, j\} = \{k, \ell\}$, then $i = k$ and $j = \ell$.
For example, $\oruga_3$ in \Cref{fig:Oruga3} is acyclic.

The \defn{incoming half-arcs} (respectively \defn{outgoing half-arcs}) at $i\in V$ in $D = (V, E)$ are the arcs of the form $\jia\in E$ (resp. $\ija\in E$) for some $j\in V$.
We denote $\mathdefn{\In_D(i)}$ and $\mathdefn{\Out_D(i)}$ the collections of incoming and outgoing half-arcs at $i$, and abbreviate to $\mathdefn{\In(i)}$ and $\mathdefn{\Out(i)}$ when $D$ is clear from the context.
Moreover, we abuse notation and, for $\alpha\in \Z$, we denote $\mathdefn{\alpha\in \In(i)}$ (resp. $\mathdefn{\alpha\in \Out(i)}$) to mean that there exists $j\in V$ satisfying $\jia\in \In(i)$ (resp. $\ija\in \Out(i)$).
For example, for $\oruga_3$ in \Cref{fig:Oruga3}, we have, among others $\Out(2) = \{\gamma, \delta\}\, (= \{3, 4\})$.

The \defn{in-degree} (resp. \defn{out-degree}) of a node $i\in V$ is $\mathdefn{d^{\In}_D(i)} \eqdef |\!\In_D(i)|$ (resp. $\mathdefn{d^{\Out}_D(i)} \eqdef |\!\Out_D(i)|$).
A \defn{source} (resp. a \defn{sink}) of $D$ is a node $i\in V$ with $d^{\In}_D(i) = 0$ (resp. $d^{\Out}_D(i) = 0$).
In \Cref{fig:Oruga3}, we have $d^{\In}_{\oruga_3}(1) = d^{\Out}_{\oruga_3}(4) = 0$ so $1$ is a source and $4$ is a sink; and for $i\in V$, we have $d^{\In}_{\oruga_3}(i) = d^{\Out}_{\oruga_3}(i) = 2$ otherwise.

A directed graph $D$ is \defn{topologically ordered} if $D = ([n], E)$ and $i < j$ for all $ij\in E$.
In \Cref{fig:Oruga3} (leftmost and middle-left), $\oruga_3$ is topologically ordered.
A \defn{topological re-ordering} is a map $L : V\to [n]$ such that the image of $D$ by $L$ is topologically ordered.
Acyclic directed graphs admit topological orders: Indeed, one can explicitly construct one by taking a sink  $t$ of $D$ (which exists by acyclicity), and $L : V\ssm\{t\} \to [n-1]$ a topological re-ordering of $D \ssm \{t\}$ (by induction), then setting $L(t) = n$ to extend $L$ to $V$.

\begin{definition}
A \defn{framing $\c F$} of an acyclic directed graph $D = (V, E)$ is a collection pairs of permutations $\c F \eqdef \bigl((\sigma_i^{\In}, \sigma_i^{\Out}) ~;~ i\in V\bigr)$ where $\mathdefn{\sigma_i^{\In}}$ is a permutation of $\In(i)$, and $\mathdefn{\sigma_i^{\Out}}$ is a permutation of~$\Out(i)$.
As a permutation is equivalent to a total order, we denote $\mathdefn{e \less_i^{\In} f}$ to mean that $e, f\in \In(i)$ satisfy $\sigma_i^{\In}(e) < \sigma_i^{\In}(f)$, and $\mathdefn{e \less_i^{\Out} f}$ for $e, f\in \Out(i)$ satisfying $\sigma_i^{\Out}(e) < \sigma_i^{\Out}(f)$.
Furthermore, we abuse notations and write $\mathdefn{\alpha \less_i^{\In} \beta}$ for $\jia, \kib\in \In(i)$ instead of $\jia \less_i^{\In} \kib$, and similarly for outgoing half-arcs.
In \Cref{fig:Oruga3}, two framings of $\oruga_3$ are depicted:
in the leftmost, we have $\gamma \less_3^{\In} \delta$ whereas in the middle-left one, we have $\delta \less_3^{\In} \gamma$, the rest is unchanged.

A \defn{framed digraph} is a pair $(D, \c F)$ with $D$ an acyclic directed graph and $\c F$ a framing of~$D$.
\end{definition}

Note that, if $i\in V$ is a source (resp. a sink) of $D$, then $\In(i) = \emptyset$ (resp. $\Out(i) = \emptyset$), and $\sigma^{\In}_i$ (resp. $\sigma^{\Out}_i$) is the trivial permutation of the empty set;
and if $d^{\In}_D(i) = 1$, then $\sigma^{\In}_i$ is the trivial permutation of a set with a single element (resp. for $\sigma^{\Out}_i$ if $d^{\Out}_D(i) = 1$).

\begin{remark}
In \cite{DKK2012--CoherentFansSpaceOfFlows}, Danilov, Karzanov and Koshevoy proved that to each framing of $D$, one can associate a unimodular, regular and flag triangulation of the flow polytope $\FlowPol$, called the \defn{DKK triangulation} of the framed digraph $(D, \c F)$.
Changing the framing changes the associated DKK triangulation.

However, the framing after a source (\ie the total order on $\Out(s)$ for $s$ a source) or before a sink (\ie the total order on $\In(t)$ for $t$ a sink) will be of no importance for the upcoming discussions on the combinatorics of framing lattices.
\end{remark}

\begin{example}\label{exm:framings}
Some framings are easy to define:
\begin{enumerate}[a]
\item For a directed graph $D$, there are $\prod_{i\in V} d^{\In}(i) \cdot d^{\Out}(i)$ possible framings.\label{item:NumberOfFramings}

\item For a topologically ordered acyclic directed graph $D = ([n], E)$, its \defn{topological framing} $\mathdefn{\c F_{\text{topo}}}$ is given by $j\alpha i \less_i^{\In} k\beta i$ and $i\alpha j \less_i^{\Out} \ija[i][k][\beta]$ for all $i\in V$ if and only if $j < k$ (given that $\jia, \kib\in \In(i)$ and $\ija, \ija[i][k][\beta] \in \Out(i)$ respectively), and $\ija \less_i^{\In} \ija[i][j][\beta]$ and $\ija \less_i^{\Out} \ija[i][j][\beta]$ if and only if $\alpha < \beta$ for $i, j\in [n]$.
The leftmost framing drawn in \Cref{fig:Oruga3} is the topological framing, but the middle-left one is not.\label{item:TopologicalFraming}

\item For a directed graph $D = (V, E)$, the corresponding \defn{arc-induced framing} $\mathdefn{\c F_{\text{arc}}}$ is given by $\alpha \less_i^{\In} \beta$ and $\alpha \less_i^{\Out} \beta$ for all $i\in V$ if and only if $\alpha < \beta$ (given that $\alpha, \beta\in \In(i)$ and $\alpha, \beta\in \Out(i)$ respectively).
Recall that for two different arcs $\ija, \klb\in E$, we have chosen $\alpha\ne \beta$ by definition.
The leftmost framing drawn in \Cref{fig:Oruga3} is the arc-induced framing, but the middle-left one is not.\label{item:ArcInducedFraming}

\item When one draws a topologically ordered directed graph $D$ in the plane with its arcs directed from left to right, a \emph{natural} way to framing it is to define $e \less_i^{\In} f$ if the arc $e$ ``enters'' the node $i$ below the arc $f$, and similarly $e \less_i^{\Out} f$ if the arc $e$ ``exits'' the node $i$ below the arc $f$.
We now make this definition precise, see \Cref{fig:Oruga3} (both leftmost and middle-left) for illustrations.
A \defn{drawing} of a topologically ordered directed graph $D = ([n], E)$ is a collection $\mathdefn{\Lambda} \eqdef (\lambda_{\ija} ~;~ \ija \in E)$ of differentiable functions $\lambda_{\ija} : [i,\, j] \to \R$ satisfying $\lambda_{\ija}(i) = \lambda_{\ija}(j) = 0$ for all $\ija \in E$, and $\lambda_{\ija}'(i) \ne \lambda_{\ija[i][k][\beta]}'(i)$ (resp. $\lambda_{\jia}'(i) \ne \lambda_{\kib}'(i)$) for all arcs with $\alpha\ne\beta$.
Given a drawing $\Lambda$ of $D = ([n], E)$, the associated \defn{drawing-induced framing} $\mathdefn{\c F_{\text{drawn}}(\Lambda)}$ is given by $\alpha \less_i^{\In} \beta$ if and only if $\lambda_{\jia}'(i) > \lambda_{\kib}'(i)$, while $\alpha\less_i^{\Out} \beta$ if and only if $\lambda_{\ija}'(i) < \lambda_{\ija[i][k][\beta]}'(i)$ (given that $\jia, \kib\in \In(i)$ and $\ija, \ija[i][k][\beta]\in \Out(i)$ respectively).
It is well-known that every directed graph admits a drawing, and it immediately implies that for all framed digraph $(D, \c F)$, there exists a drawing $\Lambda$ of $D$ such that $\c F = \c F_{\text{drawn}}(\Lambda)$.\label{item:DrawingInducedFraming}

\item A drawing $\Lambda$ of a directed graph is a \defn{plane drawing} if it has no crossing, \ie there exists no $\ija, \klb\in E$ and $t\in \,]i, j[$, $u\in \,]k, \ell[$ such that  $\lambda_{\ija}(t) = \lambda_{\klb}(u)$.
A framed digraph $(D, \c F)$ is \defn{planar} if $D$ has a unique source and a unique sink and admits a plane drawing $\Lambda$ such that $\c F = \c F_{\text{drawn}}(\Lambda)$.
The leftmost framing drawn in \Cref{fig:Oruga3} is a planar framing, but the middle-left one is not.\label{item:PlaneFraming}
\end{enumerate}
\end{example}

\subsection{Framing lattices}\label{ssec:Prelim:FramingLattices}

A \defn{path} in a directed graph $D = (V, E)$ is a sequence $i_1, \alpha_1, i_2, \alpha_2, \dots, \alpha_{r-1}, i_r$ with $i_p\in V$, $\alpha_p\in \Z$ satisfying $\ija[i_p][i_{p+1}][\alpha_p] \in E$ for all $p\in [r-1]$.
We denote $\mathdefn{i_1 \rightsquigarrow i_r}$ such a path.
In \Cref{fig:Oruga3}, $\oruga_3$ has $4$ paths of length $0$, and $6$ paths of length $1$, and $8$ paths of length $2$, and $8$ paths of length $3$, and we have $i \rightsquigarrow j$ as long as $i\leq j$.
We denote $\mathdefn{P\subseteq R}$ when a path $P$ is a subpath of a path $R$ (be careful, in case of multi-arcs, a subpath $P$ walks through the \emph{same} arcs as $R$).
A \defn{route} is a path from a source to a sink.
In \Cref{fig:Oruga3}, $\oruga_3$ has $8$ routes.
A \defn{common sub-route} of two paths $P, P'$ in a directed graph $D$ is a route of the graph $P\cap P'$ that does not contain a source nor a sink of $D$.
Two routes can have several common sub-routes, and a common sub-route can be constituted of a single point, but a common sub-route is always a connected component of $P\cap P'$ (\ie a maximal common subpath).

The total order between half-arcs given by a framing induces a total pre-order (\ie a total order with possible equality cases) on paths:
For a framed digraph $(D, \c F)$, and two paths $P, P'$ with $i\in P\cap P'$, the path $P$ is \defn{lower incoming at~$i$} than $P'$ if and only if $\alpha \less_i^{\In} \beta$ where $\jia\in P$ and $\kib\in P'$, and we denote $P \less_i^{\In} P'$; and similarly for the lower outgoing case.
Note that every two paths containing an arc ending (resp. starting) at $i$ are comparable by $\less_i^{\In}$ (resp. $\less_i^{\Out}$), but may be equal.
In \Cref{fig:Oruga3} (both middle-right and rightmost), on $\oruga_3$, the \textcolor{blue}{blue path} is lower incoming at $3$ than the \textcolor{orange}{orange path}.

Two arcs $\jia$ and $\kib$ form a \defn{left corner $(\jia,\, \kib)$} according to the framing $\c F$ if $\alpha \less_i^{\In} \beta$ is a cover relation in the total order $\less_i^{\In}$.
Respectively, two arcs $\ija$ and $\ija[i][k][\beta]$ form a \defn{right corner $(\ija,\, \ija[i][k][\beta])$} according to the framing $\c F$ if $\alpha \less_i^{\Out} \beta$ is a cover relation in the total order $\less_i^{\Out}$.
Be careful, in a corner $(e, f)$, the first arc $e$ is smaller than the second one $f$, for chosen total order.
In \Cref{fig:Oruga3}, $\oruga_3$ has two left corners $(1\alpha2, 1\beta2)$ and $(2\gamma3, 2\delta3)$, and two right corners $(2\gamma3, 2\delta3)$ and $(3\varepsilon4, 3\zeta4)$.

In a framed digraph $(D, \c F)$, two routes $R$ and $S$ with a common sub-route~$P = p\rightsquigarrow q$ have a \defn{conflict around $P$} if $\bigl(R \more_p^{\In} S$ and $R \less_q^{\Out} S\bigr)$ or if $\bigl(R \less_p^{\In} S$ and $R \more_q^{\Out} S\bigr)$, \ie if $R$ and $S$ are not in the same order incoming at $p$ than they are outgoing from $q$.
As $P$ is a common sub-route, not only a common subpath, the routes $R$ and $S$ have different arcs incoming at $p$ (resp. outgoing at $q$).
In \Cref{fig:Oruga3}, the \textcolor{blue}{blue route} and the \textcolor{orange}{orange route} are in conflict around the path composed of a single node $3$.

If the routes $R$ and $S$ have a unique conflict, namely on the sub-route $P = p\rightsquigarrow q$ with $R \more_p^{\In} S$ and $R \less_q^{\Out} S$, then the associated \defn{brick} $\mathdefn{\brick[R][S]} \eqdef (P, \kappa_p, \kappa_q)$ is the union of the path of conflict $P$ together with the left corner $\kappa_p \eqdef (\ija[i'][p][\alpha'],\, \ija[i][p][\alpha])$ and right corner $\kappa_q \eqdef (\ija[q][j][\beta],\, \ija[q][j'][\beta'])$ for $\ija[i][p][\alpha], \ija[q][j][\beta]\in R$ and $\ija[i'][p][\alpha'], \ija[q][j'][\beta']\in S$.
The \defn{first common node} of $\brick[R][S]$ is $p$, while its \defn{last} is $q$.
In \Cref{fig:Oruga3}, the brick between \textcolor{blue}{blue route} and the \textcolor{orange}{orange route} is $\bigl(\{3\},\,(2\gamma3, 2\delta3),\, (3\varepsilon4, 3\zeta4)\bigr)$.

\begin{figure}[h]
    \centering
    \includegraphics[width=0.85\linewidth]{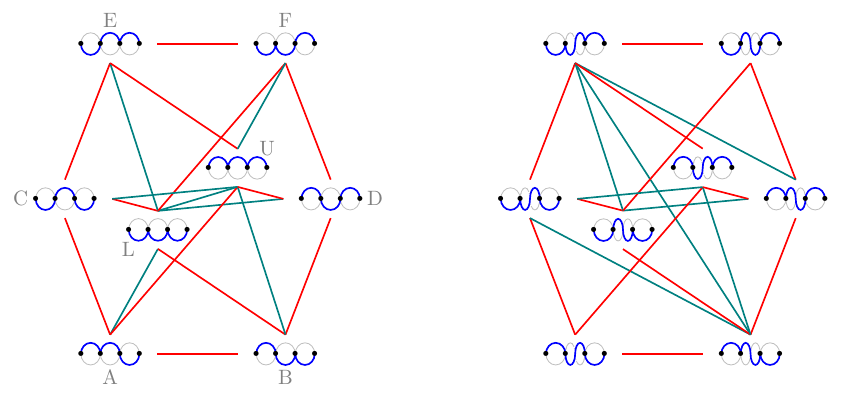}
    \caption[Two coherency graphs for two framings of $\oruga_3$]{(Left, resp. right) The coherency graphs $\Gamma_{\oruga_3, \c F}$ for the framing drawn in \Cref{fig:Oruga3} (leftmost, resp. middle-left).
    The nodes of $\Gamma_{\oruga_3, \c F}$ are the $8$ routes of $\oruga_3$, while arcs are between pairwise coherent routes (depending on the framing).
    In the left coherency graph, routes $L$ and $U$ are linked to all other routes.
    In both coherency graphs, there are $6$ cliques of routes of $4$ routes each.
    Note that the degree sequences of both coherency graphs are not the same.
    The \textcolor{red}{red thick arcs} are the edges of the flow polytope $\FlowPol[\oruga_3]$which is a cube (combinatorially): each coherency graph is the $1$-skeleton of the corresponding DKK triangulation.
    }
    \label{fig:CoherencyGraph}
\end{figure}

\begin{definition}
Two routes $R$ and $S$ are \defn{coherent} if they do not have any conflict.
The graph~$\mathdefn{\Gamma_{D, \c F}}$ whose nodes are the routes of $D$, and where two routes are linked if they are coherent, is the \defn{coherency graph} of the framed digraph $(D, \c F)$, see \Cref{fig:CoherencyGraph} for two illustrations.
A \defn{clique of routes} is an inclusion-wise maximal set of pairwise coherent routes, \ie a maximal clique (in the sense of induced complete subgraph) in~$\Gamma_{D, \c F}$.
\end{definition}

\begin{proposition}[{\cite[Poposition~1.1.3]{CeballosVonBell-FramingLattice}}]\label{thm:CliquesHaveSameCardinal}
For a framed digraph $(D, \c F)$, all cliques of routes have the same cardinality.
\end{proposition}

\begin{remark}
The coherency graph $\Gamma_{D, \c F}$ is the 1-skeleton of the DKK triangulation of $\FlowPol$ associated to the framing $\c F$.
Since a DKK triangulation is flag, its simplices are (the convex hulls of) sets of pairwise (indicator vectors of) coherent routes; while its facets (\ie maximal simplices) are in bijection with cliques of routes.

This bijection between cliques of routes and facets of a triangulation gives the proof of \Cref{thm:CliquesHaveSameCardinal}, since all facets of a triangulation of a polytope have the same dimension (\ie a triangulation is a pure simplicial complex).
\end{remark}

For a framed digraph $(D, \c F)$, two cliques of routes $\b C_1$ and $\b C_2$ are \defn{adjacent} if $|\b C_1 \ssm \b C_2| = |\b C_2 \ssm \b C_1| = 1$, \ie $\b C_1$ and $\b C_2$ share all but one route.
In this case, the pair $(R, S)$ with $\{R\} \eqdef \b C_1 \ssm \b C_2$ and $\{S\} \eqdef \b C_2 \ssm \b C_1$, is called the \defn{exchange pair of $(\b C_1, \b C_2)$}.
Conversely, two routes are \defn{exchangeable} if it is an exchange pair for two adjacent cliques of routes.
For two adjacent cliques of routes $\b C_1$ and $\b C_2$ with exchange pair $(R, S)$, as $\b C_1 \cup \b C_2$ is not a clique of routes (by maximality of $\b C_1$ and $\b C_2$), the routes $R$ and $S$ are not coherent, hence they have a conflict.
For example, in \Cref{fig:CoherencyGraph} (left), the route $A$, $B$, $L$ and $U$ form a clique and the routes $A$, $C$, $L$ and $U$ form an adjacent clique: routes $B$ and $C$ have a conflict around the node $2$.
The next theorem restricts the possible conflicts:

\begin{proposition}[{\cite[Lemma~1.1.10]{CeballosVonBell-FramingLattice}}]\label{thm:UniqueConflictingSubRoute}
For a framed digraph $(D, \c F)$, if the pair of routes $(R, S)$ is exchangeable, then $R$ and $S$ have a unique conflict.
\end{proposition}

For two adjacent cliques of routes $\b C_1$ and $\b C_2$, with exchange pair $(R, S)$, we define their \defn{brick} as $\mathdefn{\brick} \eqdef \brick[R][S]$ for the unique conflict of $R$ and $S$.

\begin{definition}
For a framed digraph $(D, \c F)$, and two adjacent cliques of routes $\b C_1$ and $\b C_2$, with exchange pair $(R, S)$.
We say that $\b C_1$ is \defn{smaller} than $\b C_2$, denoted \defn{$\b C_1 \prec \b C_2$}, if $R \more_p^\tin S$ and $R \less_q^\tout S$, where $p$ and $q$ are the first and last common nodes of $\brick$.

The \defn{framing lattice $\framinglattice$} of $(D, \c F)$ is the partially ordered set whose elements are the cliques of routes of $(D, \c F)$, and whose order relation $\preceq$ is the transitive closure of $\prec$.
\end{definition}

\begin{figure}[h]
    \centering
    \includegraphics[width=0.8\linewidth]{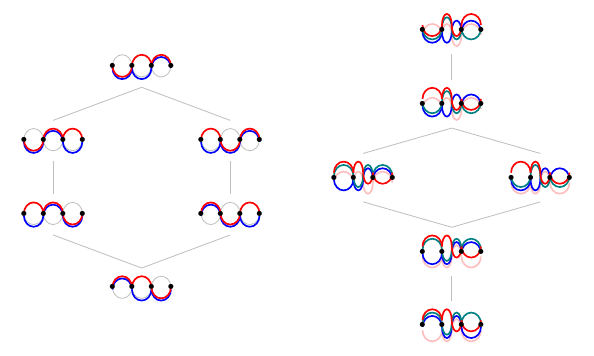}
    \caption[Two framing lattices for two framing of $\oruga_3$]{Two framing lattices for two framing of $\oruga_3$.
    We draw the Hasse diagram of the poset: elements are cliques of routes, and cover relations are between cliques sharing all but one route (smaller cliques are drawn below greater cliques).
    In the left framing lattice, we did not draw routes $L$ and $U$ in each clique since they are present in all the cliques. In the right one, we do not get the chance of such a simplification.}
    \label{fig:FramingLatticesOruga3}
\end{figure}

For the framings of $\oruga_3$ drawn in \Cref{fig:Oruga3} (leftmost and middle-left) associated to the coherency graphs of \Cref{fig:CoherencyGraph}, the corresponding framing lattices are drawn in \Cref{fig:FramingLatticesOruga3}.

The reader might worry that $\preceq$ is not an order relation.
The next theorem clarifies this point:

\begin{theorem}[{\cite[Corollaries~1.2.3 \& 1.1.6]{CeballosVonBell-FramingLattice}}]
For a framed digraph $(D, \c F)$, the framing lattice is a partially ordered set, and its Hasse diagram is the graph of adjacency of cliques, \ie the cover relations of $\framinglattice$ are exactly all the relations $\b C_1 \prec\b C_2$ for two adjacent cliques $\b C_1, \b C_2$.
\end{theorem}

The authors of \cite{CeballosVonBell-FramingLattice} proved that framing lattices are semidistributive, congruence uniform, and polygonal lattices.
We finish these preliminaries by detailing how they are polygonal lattices.

\subsection{Polygonality of framing lattices}

\paragraph{Polygonal lattices}

For a partially ordered set $\scr L$ (\aka poset) with order relation $\preceq$, and two elements $x, y\in \scr L$, the associated \defn{interval} is $\mathdefn{[x, y]} \eqdef \{z\in \scr L~;~ x \preceq z \preceq y\}$.
Two elements are \defn{comparable} if either $x\preceq y$ or $y\preceq x$, and \defn{incomparable} otherwise.
The relation $x\prec y$ is a \defn{cover relation} if $[x, y] = \{x, y\}$, we denote the $\mathdefn{x\precdot y}$ in this case, and similarly add a point to the symbol used for the order relation in order to denote the cover relation (\ie $\less$ becomes \defn{$\lessdot$}, and $<$ becomes \defn{$\ldot$}).
A \defn{chain} of \defn{length} $r$ in a poset~$\scr L$ is a sequence $x_1, x_2, \dots, x_r\in \scr L$ with $x_1\prec x_2 \prec \dots \prec x_r$.
Such a chain is \defn{saturated} if each $x_p\precdot x_{p+1}$ is a cover relation, and it is \defn{maximal} if it is saturated and $x_1$ (resp. $x_r$) is a minimum (resp. maximum) of $\scr L$.

Two elements $x, y\in \scr L$ admit a \defn{meet}, if $\{z\in \scr L ~;~ z \preceq x \text{ and } z \preceq y\}$ admits a \textbf{unique} maximum, denoted $\mathdefn{x\wedge y}$.
Two elements $x, y\in \scr L$ admit a \defn{join}, if $\{z\in \scr L ~;~ x \preceq z \text{ and } y \preceq z\}$ admits a \textbf{unique} minimum, denoted $\mathdefn{x\vee y}$.
A poset is a \defn{lattice} if every pair of elements admits a join and a meet.
For example, consider the poset $\scr P$ on $6$ elements obtained from the one of \Cref{fig:FramingLatticesOruga3} (left) by adding two cover relations: one from the left-bottom element to the right-top one, and another from the right-bottom element to the left-top one.
This poset $\scr P$ is not a lattice since the left-bottom and right-bottom elements have several upper bounds.

\begin{definition}
In a lattice $\scr L$ with order relation $\preceq$, an interval $[x, y]$ is a \defn{polygon} if it is the union of two (finite) saturated chains.
A lattice $\scr L$ is \defn{polygonal} if for all $x\in \scr L$ both:
\begin{compactenum}
\item[a.] for any two cover relations $x\precdot y$ and $x\precdot z$, the interval $[x,\, y\vee z]$ is a polygon, and
\item[b.] for any two cover relations $y\precdot x$ and $z\precdot x$, the interval $[y \wedge z,\, x]$ is a polygon.
\end{compactenum}
A polygon is \defn{bottom-rooted} in the first case, and \defn{top-rooted} in the second case.
\end{definition}

For example, consider the poset $\scr Q$ on $7$ elements obtained from the one of \Cref{fig:FramingLatticesOruga3} (left) by adding a new element which covers its minimum and is covered by its maximum.
This poset $\scr P$ is a lattice, but taking $x$ to be its minimum and $y$ and $z$ to be any element covering $x$, the interval $[x,\, y \vee z]$ is not a polygon since it contains three chains.

A polygon $[x, y]$ is a \defn{square}, \defn{pentagon}, \defn{hexagon}, etc. if the number of elements $z\in [x, y]$ is exactly $4$, $5$, $6$, etc.
A polygon $[x, y]$ is \defn{balanced} if its two saturated chains either have the same length, or have a difference of $1$ between their lengths.
Note that squares and pentagons are always balanced, as it is impossible to form a polygon containing a saturated chain of length $1$.
A balanced hexagon is illustrated in \Cref{fig:FramingLatticesOruga3} (left), a square is depicted in \Cref{fig:FramingLatticesOruga3} (right), a pentagon appears in \Cref{sfig:PH_quotient} (right) for the interval $[1234, 1432]$.

\paragraph{Polygonality of framing lattices}
We now present a reformulation of the following key theorem of von Bell and Ceballos:

\begin{theorem}[{\cite[Theorem~1.3.4]{CeballosVonBell-FramingLattice}}]\label{thm:Polygonalityframinglattices}
Framing lattices are polygonal lattices.
The polygons that can appear are squares, pentagons, and balanced hexagons.
\end{theorem}

To properly state our next theorem, we need a notion of two paths interacting with each other but with ``no other'' in a framed digraph.

\begin{definition}\label{def:Bubble}
In a framed digraph $(D, \c F)$, two paths $B_-$ and $B_+$ from a node $i$ to a node $j$ form a \defn{bubble} if
\begin{itemize}
\item the arcs $\ija[i][x][\alpha]\in B_-$ and $\ija[i][x'][\alpha']\in B_+$ (resp. $\ija[y][j][\beta]\in B_-$ and $\ija[y'][j][\beta']\in B_+$) form a right corner $(\ija[i][x][\alpha],\, \ija[i][x'][\alpha'])$ (resp. a left corner $(\ija[y][j][\beta], \, \ija[y'][j][\beta'])$), and
\item for all $k\in B_-\ssm\{i, j\}$ (resp. $k\in B_+\ssm\{i, j\}$), the arcs adjacent to $k$ in $B_-$ (resp. $B_+$) are maximal (resp. minimal) in $\less_k^{\In}$ and $\less_k^{\Out}$.
\end{itemize}
\end{definition}

\begin{figure}[htbp]
    \centering
    \includegraphics[width=0.99\linewidth]{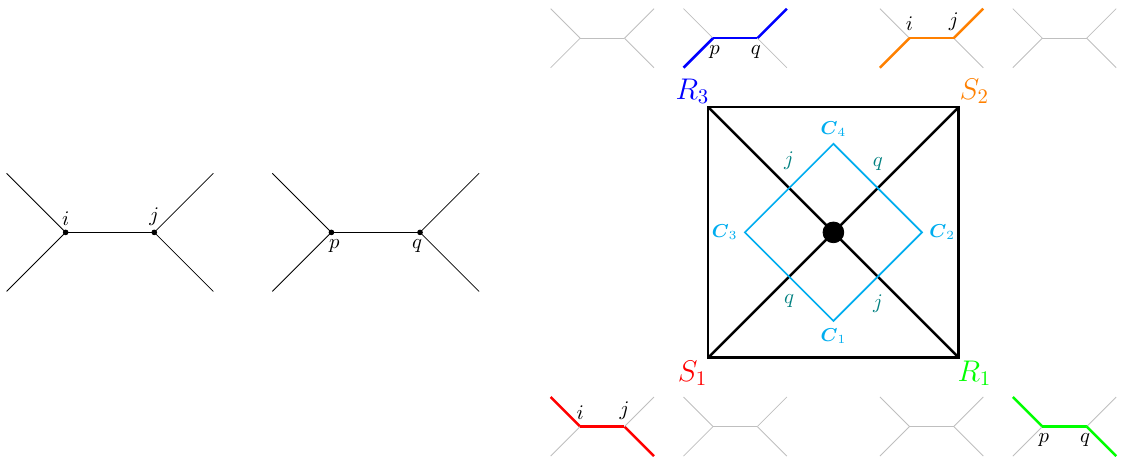}
    \caption[Prototypical square interval in a framing lattice]{A prototypical square interval in a framing lattice.
    (Left) One possible sub-framed digraph of $(D, \c F)$ formed by the four involved corners: the left corners at $i$ and $p$ and the right corners at $j$ and $q$. The path from $i$ to $j$ (resp. from $p$ to $q$) could be longer than a single arc.
    (Right) The four cliques of routes $\b C_1, \dots, \b C_4$, in \textcolor{cyan}{pale blue}, forming a square interval in the framing lattice of $(D, \c F)$. Each clique is composed of some common routes (represented by the central $\bullet$), and some distinguished routes depicted at the corner of the labeled triangle: \eg $\textcolor{green}{R_1}, \textcolor{red}{S_1}\in \b C_1$.
    }
    \label{fig:Square}
\end{figure}

\begin{figure}[htbp]
    \centering
    \includegraphics[width=0.99\linewidth]{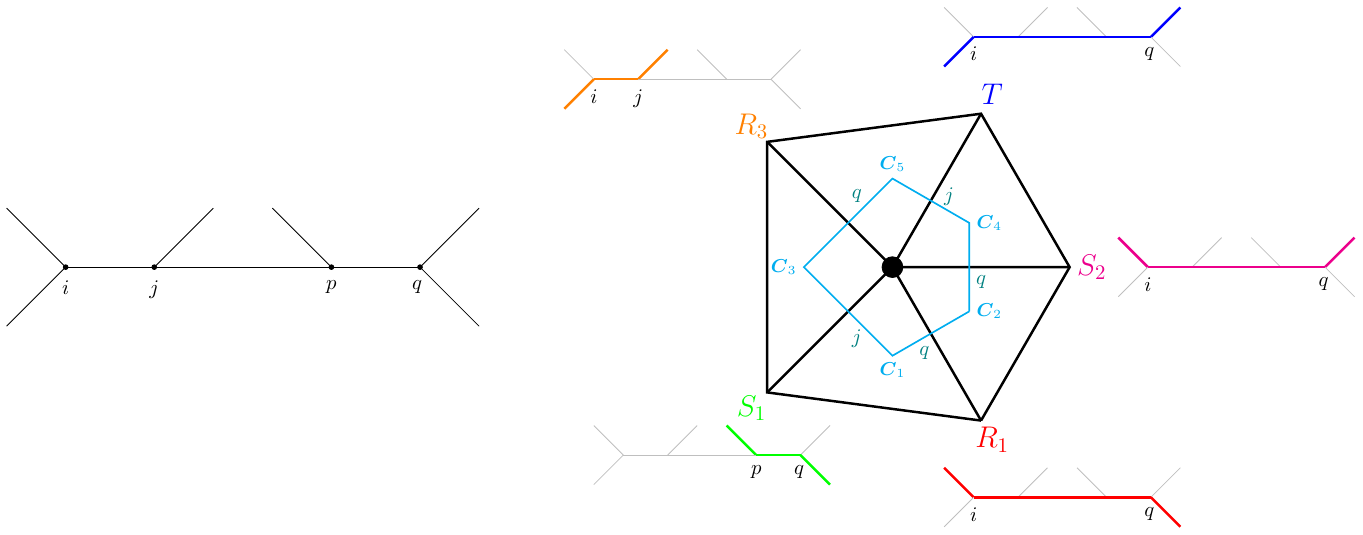}
    \caption[Prototypical pentagonal interval in a framing lattice]{
    A prototypical pentagonal interval in a framing lattice.
    (Left) One possible sub-framed digraph of $(D, \c F)$ formed by the four involved corners: the left corners at $i$ and $p$ and the right corners at $j$ and $q$. The path from $i$ to $j$ (resp. from $j$ to $p$; resp. from $p$ to $q$) could be longer than a single arc.
    (Right) The five cliques of routes $\b C_1, \dots, \b C_5$, in \textcolor{cyan}{pale blue}, forming a pentagonal interval in the framing lattice of $(D, \c F)$. Each clique is composed of some common routes (represented by the central $\bullet$), and some distinguished routes depicted at the corner of the labeled triangle: \eg $\textcolor{red}{R_1}, \textcolor{green}{S_1}\in \b C_1$.
    }
    \label{fig:Pentagon}
\end{figure}

\begin{figure}[htbp]
    \centering
    \includegraphics[width=0.99\linewidth]{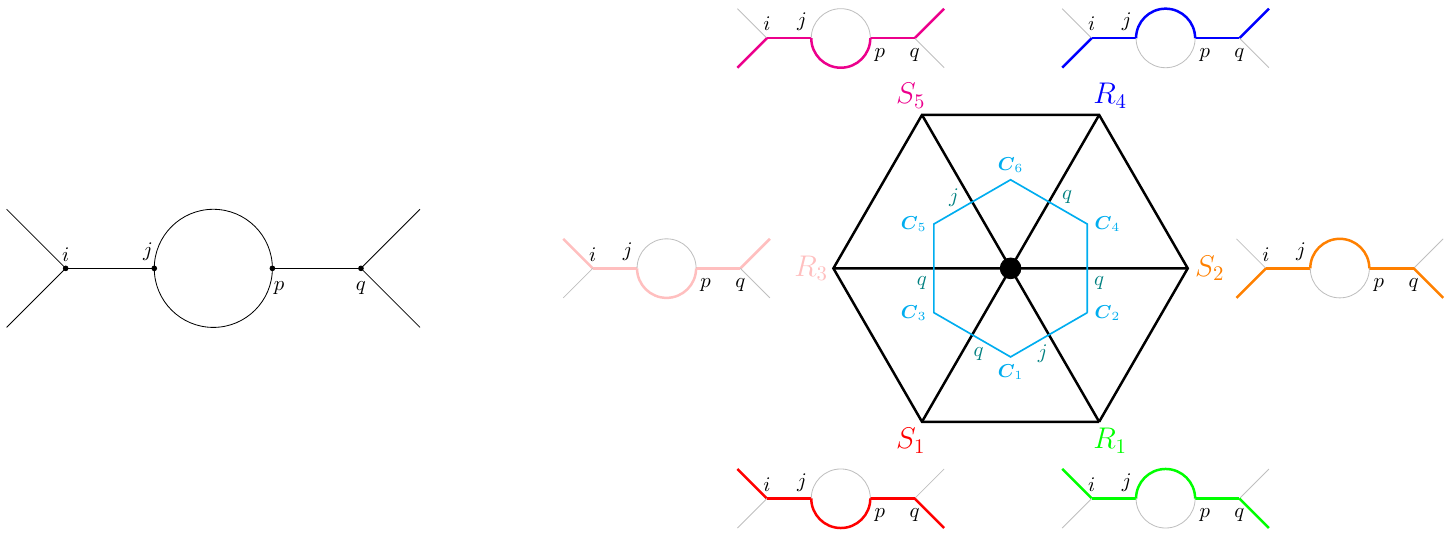}
    \caption[Prototypical hexagonal interval in a framing lattice]{
    A prototypical hexagonal interval in a framing lattice.
    (Left) One possible sub-framed digraph of $(D, \c F)$ formed by the four involved corners: the left corners at $i$ and $p$ and the right corners at $j$ and $q$. The path from $i$ to $j$ (resp. from $j$ to $p$; resp. from $p$ to $q$) could be longer than a single arc.
    (Right) The six cliques of routes $\b C_1, \dots, \b C_6$, in \textcolor{cyan}{pale blue}, forming a hexagonal interval in the framing lattice of $(D, \c F)$. Each clique is composed of some common routes (represented by the central $\bullet$), and some distinguished routes depicted at the corner of the labeled triangle: \eg $\textcolor{green}{R_1}, \textcolor{red}{S_1}\in \b C_1$.
    }
    \label{fig:Hexagon}
\end{figure}

We can now describe in detail each type of polygon in a framing lattice.
In particular, the bricks involved in the cover relations of the polygons behave as explained in the following theorems.
We refer the reader to \Cref{fig:Square,fig:Pentagon,fig:Hexagon} for an illustration of each case.

Even though they are of prime importance, we do not give the proofs of \Cref{thm:Square,thm:Pentagon,thm:Hexagon} here:
their proofs are written in \cite{CeballosVonBell-FramingLattice} where the form the heart of Section~1.3.1, culminating in their Theorem~1.3.4.
In a word, we use the same proofs but extract different information from them.
We also invite the reader to consult Figures~28, 29 and 34 of the same paper.
Different proofs can be found in the thesis of one of the authors of the present paper \cite{LoicThese}.
The difference between von Bell and Ceballos formulation and ours resides in our thorough description of the combinatorics of the framed digraph $(D, \c F)$ that the existence of a square (resp. pentagonal, resp. hexagonal) interval in $\framinglattice$ induces.
The previous authors focused on deducing from a subgraph of $(D, \c F)$ the shape of the interval in $\framinglattice$, but we prefer the other direction:
assuming that there is a square or pentagonal or hexagonal interval in $\framinglattice$, what subgraph of $(D, \c F)$ is guaranteed to exist?
Such subgraphs are formed by few paths whose interactions can be made explicit using corners, bricks, common paths, and bubbles.

\begin{theorem}\label{thm:Square}
Let $(D, \c F)$ be a framed digraph on node set $[n]$.
For $\b C_1 \precdot \b C_2$ and $\b C_1 \precdot \b C_3$ two cover relations in $\framinglattice$ such that $[\b C_1,\, \b C_2 \vee \b C_3]$ is a square,
let $\b C_1 \precdot \b C_2 \precdot \b C_4$ and $\b C_1 \precdot \b C_3 \precdot \b C_4$ be the two saturated chains of this square.
Then, there exist nodes $i, j, p, q\in [n]$ with $i < j$, and $p < q$, and $i\leq p$ such that:
\begin{enumerate}[(i)]
\item There is a path $i\rightsquigarrow j$ denoted $I$, and a path $p\rightsquigarrow q$ denoted $P$; and \label{cond:Square1}
\item There are four corners $\kappa_i \eqdef (\ija[x][i][\alpha],\, \ija[x'][i][\alpha'])$, $\kappa_j \eqdef (\ija[j][y][\beta], \ija[j][y'][\beta'])$, $\kappa_p \eqdef (\ija[v][p][\gamma], \ija[v'][p][\gamma'])$ and $\kappa_q \eqdef (\ija[q][w][\delta], \ija[q][w'][\delta'])$; and \label{cond:Square2} %
\item If there is a path $j \rightsquigarrow p$, namely $B$ with $\ija[j][y][\beta]\in B$ and $\ija[v][p][\gamma]\in B$ (resp. $\ija[j][y'][\beta']\in B$ and $\ija[v'][p][\gamma']\in B$), then there is $k\in B\ssm\{i, j\}$ such that one of the arcs adjacent to $k$ in $B$ is not maximal (resp. minimal) in $\less_k^{\In}$ and $\less_k^{\Out}$; and \label{cond:Square3}
\item We have: %
\begin{itemize}
    \item $\brick = \bigl(I,\, \kappa_i,\, \kappa_j\bigr)$,
    \item $\brick[\b C_2][\b C_4] = \bigl(P,\, \kappa_p,\, \kappa_q\bigr)$,
    \item $\brick[\b C_1][\b C_3] = \bigl(P,\, \kappa_p,\, \kappa_q\bigr)$,
    \item $\brick[\b C_3][\b C_4] = \bigl(I,\, \kappa_i,\, \kappa_j\bigr)$.
\end{itemize} \label{cond:Square4}
\end{enumerate}
\end{theorem}

\begin{remark}
Looking at \Cref{fig:Pentagon}, the reader shall imagine that there are ``many possibilities'' for square intervals.
To be clear, if there is a square interval in $\framinglattice$, then there exists a sub-framed digraph inside $(D, \c F)$ which is a form similar to the one of the framed digraph on the left of \Cref{fig:Square}.
A precise and intellectually more satisfying version of this remark can be found in \Cref{rmk:Hexagon}.
\end{remark}

\newpage
\textcolor{white}{Nothing}
\newpage

\begin{theorem}\label{thm:Pentagon}
Let $(D, \c F)$ be a framed digraph on node set $[n]$.
For $\b C_1 \precdot \b C_2$ and $\b C_1 \precdot \b C_3$ two cover relations in $\framinglattice$ such that $[\b C_1,\, \b C_2 \vee \b C_3]$ is a pentagon,
let $\b C_1 \precdot \b C_2 \precdot \b C_4 \precdot \b C_5$ and $\b C_1 \precdot \b C_3 \precdot \b C_6$ be the two saturated chains of this pentagon.
Then, there exist nodes $i, j, p, q\in [n]$ with $i < j < p < q$ such that:
\begin{enumerate}[(i)]
\item There is a path $i\rightsquigarrow j$ denoted $I$, and a path $p\rightsquigarrow q$ denoted $P$; and \label{cond:Penta1}
\item There are four corners $\kappa_i \eqdef (\ija[x][i][\alpha],\, \ija[x'][i][\alpha'])$, $\kappa_j \eqdef (\ija[j][y][\beta], \ija[j][y'][\beta'])$, $\kappa_p \eqdef (\ija[v][p][\gamma], \ija[v'][p][\gamma'])$ and $\kappa_q \eqdef (\ija[q][w][\delta], \ija[q][w'][\delta'])$; and\label{cond:Penta2} %
\end{enumerate}
\begin{multicols}{2}
\centering \textbf{Either}
\begin{enumerate}
\item[(iii)] There is one path $j \rightsquigarrow p$, namely $B$ with $\ija[j][y][\beta]\in B$ and $\ija[v][p][\gamma]\in B$, and there is no path $j\rightsquigarrow p$, which forms a bubble with $B$ and contains both $\ija[j][y'][\beta']$ and $\ija[v'][p][\gamma']$; moreover, for all $k\in B\ssm\{i, j\}$, the arcs adjacent to $k$ in $B$ are maximal in $\less_k^{\In}$ and $\less_k^{\Out}$; and\label{cond:Penta3} %
\item[(iv)] We have: %
\begin{itemize}
    \item $\brick = \bigl(P,\, \kappa_p,\, \kappa_q\bigr)$,
    \item $\brick[\b C_2][\b C_4] = \bigl(I\cup B\cup P,\, \kappa_i,\, \kappa_q\bigr)$,
    \item $\brick[\b C_4][\b C_5] = \bigl(I,\, \kappa_i,\, \kappa_j\bigr)$,
    \item $\brick[\b C_1][\b C_3] = \bigl(I,\, \kappa_i,\, \kappa_j\bigr)$,
    \item $\brick[\b C_3][\b C_5] = \bigl(P,\, \kappa_p,\, \kappa_q\bigr)$.
\end{itemize} \label{cond:Penta4}
\end{enumerate}

\columnbreak

\centering\textbf{Or}
\begin{enumerate}
\item[(iii')] There is one path $j \rightsquigarrow p$, namely $B$ with $\ija[j][y'][\beta']\in B$ and $\ija[v'][p][\gamma']\in B$, and there is no path $j\rightsquigarrow p$, which forms a bubble with $B$ and contains both $\ija[j][y][\beta]$ and $\ija[v][p][\gamma]$; moreover, for all $k\in B\ssm\{i, j\}$, the arcs adjacent to $k$ in $B$ are minimal in $\less_k^{\In}$ and $\less_k^{\Out}$; and \label{cond:Penta3bis} %
\item[(iv')] We have: %
\begin{itemize}
    \item $\brick = \bigl(I,\, \kappa_i,\, \kappa_j\bigr)$,
    \item $\brick[\b C_2][\b C_4] = \bigl(I\cup B\cup P,\, \kappa_i,\, \kappa_q\bigr)$,
    \item $\brick[\b C_4][\b C_5] = \bigl(P,\, \kappa_p,\, \kappa_q\bigr)$,
    \item $\brick[\b C_1][\b C_3] = \bigl(P,\, \kappa_p,\, \kappa_q\bigr)$,
    \item $\brick[\b C_3][\b C_5] = \bigl(I,\, \kappa_i,\, \kappa_j\bigr)$.
\end{itemize} \label{cond:Penta4bis}

\end{enumerate}
\end{multicols}

\end{theorem}

\begin{remark}
Looking at \Cref{fig:Pentagon}, the reader shall understand that there are ``two possibilities'' for pentagonal intervals.
More precisely, if there is a pentagonal interval in $\framinglattice$, then there exists a sub-framed digraph inside $(D, \c F)$ which is either of the form shown on the left of \Cref{fig:Pentagon}, or of the form of its symmetric along the horizontal axis.
\end{remark}

\newpage

\begin{theorem}\label{thm:Hexagon}
Let $(D, \c F)$ be a framed digraph on node set $[n]$.
For $\b C_1 \precdot \b C_2$ and $\b C_1 \precdot \b C_3$ two cover relations in $\framinglattice$ such that $[\b C_1,\, \b C_2 \vee \b C_3]$ is a balanced hexagon,
let $\b C_1 \precdot \b C_2 \precdot \b C_4 \precdot \b C_6$ and $\b C_1 \precdot \b C_3 \precdot \b C_5 \precdot \b C_6$ be the two saturated chains of this balanced hexagon.
Then, there exist nodes $i, j, p, q\in [n]$ with $i < j < p < q$ such that:
\begin{enumerate}[(i)]
\item There is a path $i\rightsquigarrow j$ denoted $I$, and a path $p\rightsquigarrow q$ denoted $P$; and \label{cond:Hexa1}
\item There are four corners $\kappa_i \eqdef (\ija[x][i][\alpha],\, \ija[x'][i][\alpha'])$, $\kappa_j \eqdef (\ija[j][y][\beta], \ija[j][y'][\beta'])$, $\kappa_p \eqdef (\ija[v][p][\gamma], \ija[v'][p][\gamma'])$ and $\kappa_q \eqdef (\ija[q][w][\delta], \ija[q][w'][\delta'])$; and \label{cond:Hexa2} %
\item There are two paths $j \rightsquigarrow p$ forming a bubble, namely one path $B_-$ with $\ija[j][y][\beta]\in B_-$ and $\ija[v][p][\gamma] \in B_-$, and the other one $B_+$ with $\ija[j][y'][\beta']\in B_+$ and $\ija[v'][p][\gamma'] \in B_+$; and \label{cond:Hexa3} %
\item We have: %
\begin{itemize}
    \item $\brick = \bigl(I,\, \kappa_i,\, \kappa_j\bigr)$,
    \item $\brick[\b C_2][\b C_4] = \bigl(I\cup B_+\cup P,\, \kappa_i,\, \kappa_q\bigr)$,
    \item $\brick[\b C_4][\b C_6] = \bigl(P,\, \kappa_p,\, \kappa_q\bigr)$,
    \item $\brick[\b C_1][\b C_3] = \bigl(P,\, \kappa_p,\, \kappa_q\bigr)$,
    \item $\brick[\b C_3][\b C_5] = \bigl(I\cup B_-\cup P,\, \kappa_i,\, \kappa_q\bigr)$,
    \item $\brick[\b C_5][\b C_6] = \bigl(I,\, \kappa_i,\, \kappa_j\bigr)$.
\end{itemize} \label{cond:Hexa4}
\end{enumerate}
\end{theorem}

\begin{remark}\label{rmk:Hexagon}
We presented the different intervals from smallest to biggest (\ie from squares to hexagons) but the reader should sometimes think in the reverse order since hexagons force a unique combinatorial structure, whereas pentagons force two possible combinatorial structures, and squares force all the remaining possible ones.
More precisely, fix two cover relations in $\framinglattice$ which share their minimum.
These cover relations are associated to two bricks:
say one is from $\kappa_i$ to $\kappa_j$, and the other is from $\kappa_p$ to $\kappa_q$.
\begin{compactitem}
\item
If both bricks are linked by a bubble, then they are associated to a hexagonal interval in $\framinglattice$, and we have the exact combinatorics of \Cref{fig:Hexagon}.

\item 
If there is no bubble, but both bricks are linked by a path which respects the framing (\ie the path goes from top of $\kappa_j$ to the top of $\kappa_p$, or it goes from the bottom of $\kappa_j$ to the bottom of $\kappa_p$), then the associated interval is a pentagon, and we have the combinatorics of \Cref{fig:Pentagon} or its symmetric.

\item
Otherwise, the associated interval is a square, and we have a combinatorial structure akin to the one of \Cref{fig:Square}.
\end{compactitem}

The reader should think of this as a process to leverage information: first, one sees some intervals in $\framinglattice$, then one deduces the existence of a sub-framed digraph in $(D, \c F)$, thus one can label the cover relations of $\framinglattice$ by the associated bricks.
From there, one can deduce the existence of new cliques (beyond the intervals at stake), or delve into the combinatorics of $(D, \c F)$.
\Cref{sec:NonFramingQuotient} will heavily rely on this method.
\end{remark}

\section{Planar framing lattices}\label{sec:Planar}

\begin{figure}[htpb]
    \centering
    \includegraphics[width=\linewidth]{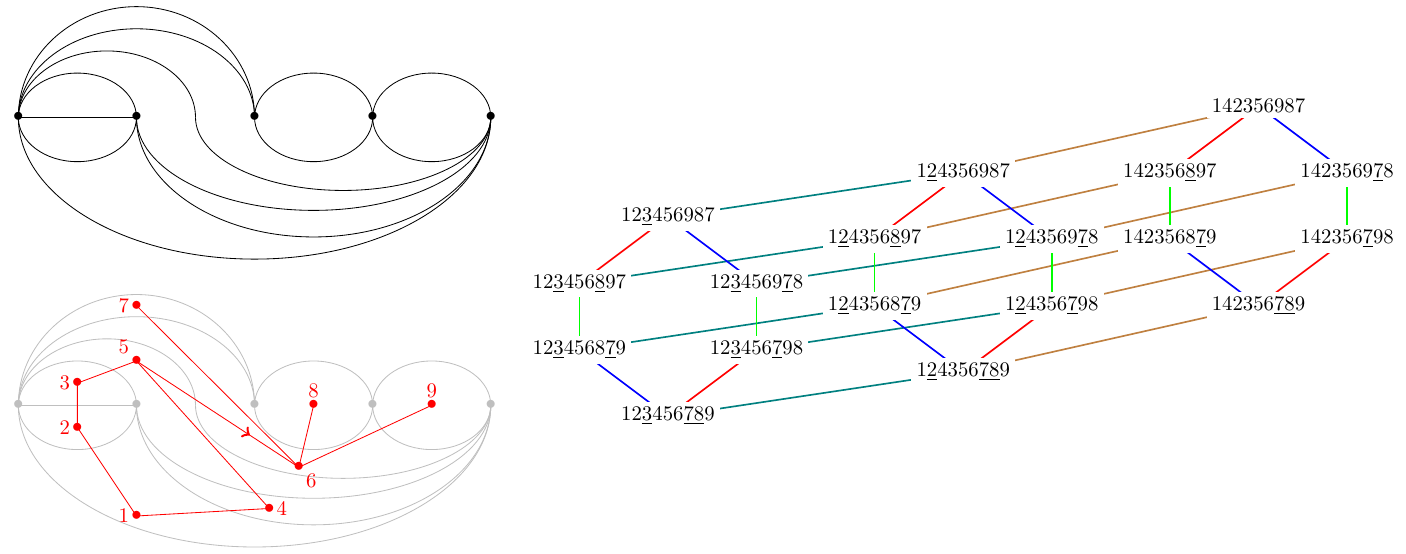}
    \caption[Framing lattices of planar framed digraphs as poset of linear extensions.]
    {(Top left) A planar framed digraph $(D, \c F)$.
    All arcs are directed from left to right.
    (Bottom left) Its poset of bubbles $\scr B(D, \c F)$ (where $5\less 6$) labeled using the linear extension~$\LeftFirstOrdering$.
    (Right) Its framing lattice $\framinglattice$ where each element is written as linear extension in $\scr E\bigl(\scr B(D, \c F), \LeftFirstOrdering\bigr)$ with ascents underlined, and two cover relations are colored the same if they correspond to the same inversion, \eg in \textcolor{blue}{blue} for the inversion $(7, 8)$.
    Each color correspond to a pair of incomparable elements in the poset of bubbles.
    }
    \label{fig:PlanarFramedDigraph}
\end{figure}

The goal of this section is to provide a class of framed digraphs on which the combinatorics of framing lattices (cliques of routes, bricks, comparison between cliques, etc.) are far easier to understand than those in the general case.
Especially, most of the proofs are heavily inspired by drawings, the most prominent ones being summarized in \Cref{fig:PlanarFramedDigraph}.
We invite the reader to first look at the figures, then read the main constructions, especially the start of \Cref{ssec:Planar:ArePosetOfLinExt}, then \Cref{def:BubbleRelations,def:PosetBubbles,lem:RoutesAreBubblesPlanarCase,prop:Planar:CliquesAreLinearExt,thm:Planar:framinglatticeIsLinearExtPoset} which is the key result of this section.
Then, as applications of these results, one can consider \Cref{thm:Planar:SubFramedDigraphYieldsSubframinglattice,thm:Planar:FramingLatticeAreSB,thm:Planar:MobiusFullLattice}.

After searching the literature, it seems that several authors have thought about planar framed digraphs, yet the details of the behavior of their framing lattices are not to be found in another article, as far as we are aware.
In particular, it has already been proven by Postnikov that the flow polytope $\FlowPol$ of a planar graph $D$ is integrally equivalent to the order polytope $\pol[Ord]_{\scr B(D, \c F)}$ of its poset of bubbles (defined thereafter in \Cref{def:PosetBubbles}), see \cite[Section~3.2 \& Theorem~3.11]{MeszarosMoralesStricker-FlowPolytopesOderPolytopes} for a contextualization.
From there, one can establish that the DKK triangulation of $\FlowPol$ associated to a planar framed digraph $(D, \c F)$ is combinatorially equivalent to Stanley \cite{Stanley1986TwoPosetPolytopes}'s triangulation of the order polytope $\pol[Ord]_{\scr B(D, \c F)}$ using hyperplanes.
Consequently, the dual graph of the DKK triangulation of $\FlowPol$ induced by the framed digraph $(D, \c F)$ is isomorphic to the graph of linear extensions of the poset of bubbles $\scr B(D, \c F)$.
From there, it remains to address the orientation of this graph of linear extensions into the framing lattice $\framinglattice$.

We prefer to give a more direct and combinatorial presentation of the construction of the framing lattices of planar framed digraphs.
The experts should keep in mind, while reading, the geometric counter-parts described above.
To explore these geometric aspects, we refer the interested reader to Berggren's article \cite{Berggren2026-FramingPosets} devoted to triangulations of flow polytopes for planar framed digraphs.

\subsection{Are posets of linear extensions of their poset of bubbles}\label{ssec:Planar:ArePosetOfLinExt}

Recall that a framed digraph $(D, \c F)$ is \defn{planar} if $D$ is a planar digraph with a unique source and a unique sink, and $\c F$ is a drawing induced framing of a plane drawing, see \Cref{exm:framings}~\eqref{item:PlaneFraming}.
In this section, we focus on framing lattices of planar framed digraphs, as a lot of notions are far easier to understand in this setting, see \Cref{fig:PlanarFramedDigraph} for a general illustration.

\begin{center}
\begin{tabular}{c|c}
Framed digraphs & Planar framed digraphs \\ \hline
\textcolor{lightgray}{None} & Poset of bubbles \\
Routes & (Lower) ideals of bubbles \\
Compatible pairs of routes & Nested ideals of bubbles \\
Cliques of routes & Linear extensions of the poset of bubbles \\
Framing lattice & Poset of linear extensions of bubbles
\end{tabular}
\end{center}

\begin{figure}[htpb]
\centering
\begin{subfigure}{0.45\textwidth}
    \includegraphics[width=\textwidth]{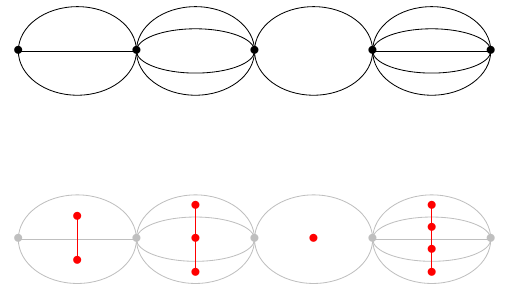}
    \caption{Multi-oruga $(2, 3, 1, 4)$}
    \label{sfig:MultiOruga}
\end{subfigure}
\hfill
\begin{subfigure}{0.45\textwidth}
    \includegraphics[width=\textwidth]{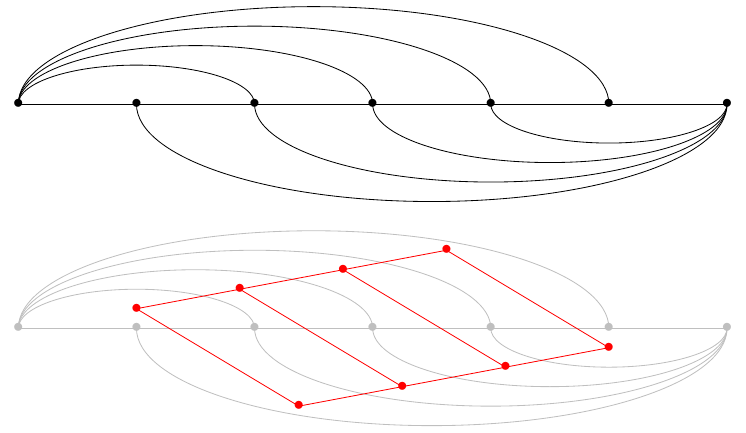}
    \caption{Planar $7^{\text{th}}$ caracol}
    \label{sfig:Caracol}
\end{subfigure}
    \caption{Two planar framed digraphs on top with their poset of bubbles in \textcolor{red}{red}.
    }
    \label{fig:MultiOruga_Caracol}
\end{figure}

\begin{example}\label{exm:Planar:PositiveExample}
Examples of framing lattices of planar framed digraphs can be found in \cite[Part 2]{CeballosVonBell-FramingLattice}, in particular, they include:
\begin{compactitem}
\item the Boolean lattices (see \Cref{fig:HyperOruga} (right) and \cite[Section~2.1]{CeballosVonBell-FramingLattice}),
\item the weak orders on permutations (see \Cref{fig:S3} and \cite[Example~1.2.4]{CeballosVonBell-FramingLattice}),
\item the lattices of multi-permutations (see \Cref{sfig:MultiOruga} and \cite[Example~1.5.13]{CeballosVonBell-FramingLattice}),
\item the Dyck lattices (see \Cref{sfig:Caracol} and \cite[Section~3]{FerrariPinzani2005-DyckLattice} and \cite[Example~1.2.7]{CeballosVonBell-FramingLattice}), and the $\nu$-Dyck lattices (\cite[Section~2.2.1]{Cheneviere2023Thesis} and \cite[Section~2.4]{CeballosVonBell-FramingLattice}).
\end{compactitem}
\end{example}

\begin{example}\label{exm:Planar:DisjointUnion}
The product of two framing lattices $\framinglattice\times\framinglattice[D'][\c F']$ of planar framed digraphs $(D, \c F)$ and $(D', \c F')$ is the framing lattice of a planar framed digraph:
let $n$ (resp. $m$) be the number of vertices of $D$ (resp. $D'$),
draw $(D, \c F)$ inside $[1, n]\times \R$ and $(D', \c F')$ inside $[n+1, n+m+1]\times \R$, add arcs from the artificial source at $(0, 0)$ (resp. artificial sink at $(n+m+2, 0)$) and the nodes at $(1, 0)$ and $(n+1, 0)$ (resp. at $(n, 0)$ and $(n+m+1, 0)$).
Adding these arcs can easily be done without infringing the planarity of the framed digraph, since the framing at the source (resp. sink) does not influence the resulting framing lattice.
\end{example}

Recall from \Cref{def:Bubble} that a \defn{bubble} in a frame digraph is a pair formed by a lower and a upper path starting and ending at a common vertex such that there is no edge incoming or out-going up from the lower path nor incoming or out-going down from the upper path.
In particular, if $(D, \c F)$ is a planar framed digraph and $\Lambda$ the associated plane drawing (thought as a collection of curves in the plane $\R^2$), then the bubbles of $(D, \c F)$ are in bijection with the bounded connected components of $\R^2\ssm \Lambda$: the boundary of each region is the drawing of the lower and upper path of the associated bubble.
The \defn{region $r(B)$} associated to a bubble $B$ is the closure of the connected component of $\R^2\ssm \Lambda$ whose boundary is formed by the two paths of $B$.
Note that the unbounded region of $\R^2\ssm \Lambda$ is not considered a bubble:
for example, the planar framed digraph of \Cref{fig:PlanarFramedDigraph} (left) has $9$ bubbles and splits the plane $\R^2$ in $9$ bounded regions. 
Since we have assumed that $D$ has a unique source and a unique sink, each $r(B)$ is homeomorphic to an open disk, otherwise the boundary of $r(B)$ would not be connected, yielding a disconnected (acyclic) digraph $D$ (which has at least 2 sources).

In what follows, we will give graph-theoretic definitions since we need our proofs to deal with framed digraphs rather than drawings, but the reader should first look at the Figures if he or she want to seize the core of the combinatorics at stake.

\begin{definition}\label{def:BubbleRelations}
For a planar framed digraph $(D, \c F)$ with plane drawing $\Lambda$ and two of its bubbles $B = (B_-, B_+)$ and $B' = (B'_-, B'_+)$, we say that $\mathdefn{B \less B'}$ if $B_+\cap B'_-$ contains at least one arc.
Equivalently, $B\less B'$ if, in the drawing $\Lambda$, the region $r(B)$ shares a part of its boundary with the region $r(B')$ and lies below this boundary.
See \Cref{fig:PlanarFramedDigraph} (bottom left) for an illustration.
\end{definition}

The relation $\less$ on bubbles is clearly anti-symmetric.
Recall that for a set of elements $X$ endowed with a reflexive and anti-symmetric relation $\lesseq$, the associated \defn{transitive closure} is the poset on $X$ defined by $x \lesseq y$ for $x, y\in X$ if there exists $x_0, \dots, x_r\in X$ such that $x = x_0 \lesseq \dots \lesseq x_r = y$.

\begin{lemma}\label{lem:Planar:BubbleComparisionIsOkay}
The transitive closure of $\lesseq$ on bubbles is anti-symmetric. 
\end{lemma}

\begin{proof}
This seems evident when looking at a drawing but turns out more subtle than one may think, as we need that $D$ has a unique source and a unique sink for it to hold.

Suppose that there are bubbles $B$ and $B'$ such that $B \lesseq B'$ and $B'\lesseq B$ but $B\ne B'$.
Without loss of generality and up to removing arcs of $D$ (so as to merge some bubbles into a single one), we can consider that $B_+\cap B'_-$ contains an arc $i\alpha j$ and $B_-\cap B'_+$ contains an arc $k\beta\ell$.
We chose $i$ and $k$ minimal.
Let $s$ (resp. $s'$) be the source of $B$ (resp. $B'$), \ie $s = \min B_+\cap B_-$ (resp. $s' = \min B'_+\cap B'_-$).
We assume that $s\leq s'$, and denote $\lambda_+$ the almost everywhere differentiable function $[s, i]\to \R$ formed by the union of the drawing of the arcs from $s$ to $i$.
We denote $\lambda_-$ (resp. $\lambda'_+$ and $\lambda'_-$) for the similar function $[s, j]\to \R$ (resp. $[s', i]\to \R$ and $[s', j]\to \R$).
By minimality of $i$ and $j$, the drawing given by the four functions has no crossing.
Hence, the union of this drawing forms a closed curve in the plane, so it defines an bounded region: let $\gamma: [s, s'] \to \R$ be a differentiable function whose curve is contained in the interior of this bounded region except for $\gamma(s) = 0$ and $\gamma(s') = 0$.

Following $\gamma$ then $\lambda'_-$ yields a path from $s$ to $i$.
Since $B'$ is a bubble and $i\in B'_-$, the curve given by $\lambda_+$ is above the one given by $\lambda'_-$ at $i$, \ie $\lambda_+(i) < \lambda'_-(i)$.
Thus, by the intermediate value theorem, as this curve do not cross the one of $\lambda_+$, we have $\lambda_+(s) > \gamma(s)$.
Symmetrically, we get $\lambda_-(s) < \gamma(s)$.
Yet, this is a contradiction:
by definition of $B_+$ and $B_-$, we get $\lambda_-(s) < \lambda_+(s)$.
\end{proof}

\begin{definition}\label{def:PosetBubbles}
The \defn{poset of bubbles $\scr B(D, \c F)$} of the planar framed digraph $(D, \c F)$ is the partially ordered set on bubbles which is the transitive closure of $\less$.
See \Cref{fig:PlanarFramedDigraph} (bottom left), \ref{fig:MultiOruga_Caracol} and \ref{fig:HyperOruga}~(right) for illustrations.
By \Cref{lem:Planar:BubbleComparisionIsOkay} it is a poset.
\end{definition}

\begin{figure}[h]
    \centering
    \includegraphics[width=\linewidth]{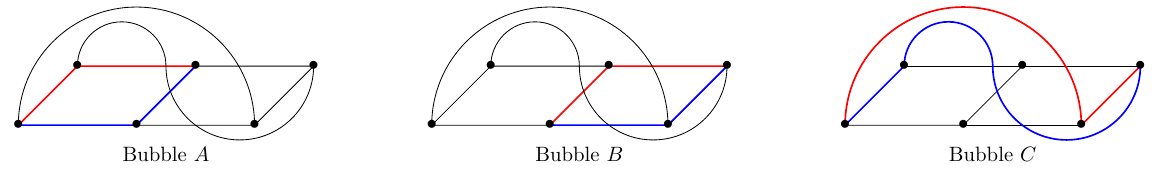}
    \caption{A digraph and its drawing-induced framing, with $3$ bubbles that do not form a poset.}
    \label{fig:BubblesNonPoset}
\end{figure}

\begin{remark}
As drawn in \Cref{fig:BubblesNonPoset}, if $(D, \c F)$ is not planar, then the comparison between bubbles does not necessarily yield a poset.
Indeed, in \Cref{fig:BubblesNonPoset}, we have $A\less B \less C\less A$.
\end{remark}

In a poset $\c P$, a \defn{(lower) ideal} is a collection of elements $\c I\subseteq \c P$ such that if $y\in \c I$ and $x \in \c P$ satisfy $x \lesseq y$, then $x\in \c I$.
For $x\in \c P$, the \defn{ideal generated by $x$} is $\mathdefn{\langle x\rangle} \eqdef \{y \in \c P ~;~ y \lesseq x\}$.

The following is illustrated in \Cref{fig:PlanarFramedDigraph} (top right).

\begin{lemma}\label{lem:RoutesAreBubblesPlanarCase}
The routes of $D$ are in bijection with the (lower) ideals of $\scr B(D, \c F)$.
Explicitly, if $\c I\subseteq \scr B(D, \c F)$ is an ideal, then $\mathdefn{R(\c I)} \eqdef \left(\bigcup_{B\in \c I} B_+\right) \ssm \left(\bigcup_{B\in \c I} B_-\right)$ is the associated route of $D$.
We denote $\mathdefn{\c I(R)}$ the ideal of bubbles associated to the route $R$ of $D$, \ie the ideal $\c I$ of $\scr B(D, \c F)$ such that $R = R(\c I)$.
Equivalently, $\c I(R)$ is the set of bubbles which are below $R$ in planar drawing $\Lambda$ of $(D, \c F)$.
\end{lemma}

\begin{proof}
Let $(D, \c F)$ be a planar framed digraph with plane drawing $\Lambda$.
Consider the disk $\mathbb D$ obtained by removing the unbounded connected component of $\R^2\ssm \Lambda$ from $\R^2$.
Every route $R$ of $D$ splits the disk $\mathbb D$ into two connected components: let $\c I(R)$ be the collection of bubbles associated to the lower connected component of $\mathbb D\ssm R$.
By definition if $B'\in \ I$ and $B\lessdot B'$, then $B$ shares a part of the lower boundary of $B$, so $B\in \c I(R)$: thus, $\c I(R)$ is a (lower) ideal of $\scr B(D, \ F)$.
The map $\c I \mapsto \left(\bigcup_{B\in \c I} B_+\right) \ssm \left(\bigcup_{B\in \c I} B_-\right)$ is the reciprocal of $R\mapsto \c I(R)$, proving that ideals of bubbles and routes are in bijection.
\end{proof}

\begin{remark}
For any poset $\c P$, its ideals can be ordered by inclusion.
By Birkhoff's theorem \cite{Birkhoff1937-RingsOfSets}, it is well-known that the resulting poset of ideals is a distributive lattice.
Thus, for a planar framed digraph $(D, \c F)$, its routes admit a natural ``bottom to top'' ordering whose resulting poset is a distributive lattice.
Be careful, this distributive lattice on routes of a planar framed digraph shall not be confused with the corresponding framing lattice.

In the general case, routes are not organized in such a poset.
\end{remark}

\begin{remark}
The number of bubbles of a planar framed digraph is the number of faces of $D$ as a planar graph (minus $1$).
Note that this number does not depend on the framing nor on the chosen plane embedding: by Euler formula, it is equal to the number of edges of $D$ minus its number of vertices plus $1$.

By \Cref{lem:RoutesAreBubblesPlanarCase}, the number of ideals in the poset of bubbles is also independent of the framing and of the plane embedding, as it is the number of routes.
Since routes depend only on the digraph $D$ and not on the framing $\c F$, this is consistent.
However, the poset of bubbles itself (thus the coherence between routes) depends heavily on the framing.
\end{remark}

\begin{proposition}\label{prop:Planar:CompatibleRoutesAreContainedIdeal}
In a planar framed digraph $(D, \c F)$, two routes $R$ and $R'$ are compatible if and only if $\c I(R)$ and $\c I(R')$ are nested, \ie $\c I(R) \subseteq \c I(R')$ or $\c I(R') \subseteq \c I(R)$.
\end{proposition}

\begin{proof}
Two routes are compatible if and only if they do not cross according to the framing, \ie if and only if their drawings do not cross in the plane drawing.
The latter is equivalent to the lower connected components of $\mathbb D\ssm R$ and $\mathbb D\ssm R'$ being contained in each other.
\end{proof}

For a poset $\c P$ with $n$ elements, a \defn{linear extension} is an increasing injective map $\sigma : \c P\to [n]$, that is if $x \less y$ in $\c P$, then $\sigma(x) < \sigma(y)$.
For two ideals $\c I$ and $\c I'$ of $\c P$ we have $\c I\subseteq\c I'$ if and only if for all $x\in \max\c I$ and $y\in \max \c I'$ we have $x \less y$.
Hence, maximal chains $(\c I_1, \dots, \c I_m)$ of non-empty ideals of $\c P$ with $\c I_j\subseteq \c I_{j+1}$ for all $j\in [m-1]$ are in bijection with linear extensions of this poset, via $\sigma(\max\c I_j) = j$, where, by maximality, $|\c I_j \ssm \c I_{j-1}| = 1$ for all $2 \leq j\leq m$.

It is a good exercise to pick one linear extension from \Cref{fig:PlanarFramedDigraph} (right) and identify the associated clique of $10$ routes.

\begin{proposition}\label{prop:Planar:CliquesAreLinearExt}
In a planar framed digraph $(D, \c F)$, the (maximal) cliques of routes are in bijection with linear extensions of the poset of bubbles $\scr B(D, \c F)$.
For a linear extension $\sigma$ of $\scr B(D, \c F)$, the associated clique of routes is $\mathdefn{\b C(\sigma)} \eqdef \bigl\{R\bigl(\langle \sigma^{-1}(i)\rangle\bigr) ~;~ i\in [n]\bigr\}$.
For a clique of routes $\b C$, the associated linear extension is $\mathdefn{\sigma_{\b C}}: B \mapsto \min\{|\c I(R)|~;~ B\in \c I(R),\, R\in \b C\}$.
\end{proposition}

\begin{proof}
By \Cref{prop:Planar:CompatibleRoutesAreContainedIdeal},
the routes $(R_1, \dots, R_m)$ are pairwise compatible if and only if the ideals $(\c I(R_1), \dots, \c I(R_m))$ are pairwise comparable by inclusion, \ie if $(\c I(R_1), \dots, \c I(R_m))$ forms a chain of ideals.
Hence, if $\b C$ is a maximal clique of routes, then $\sigma_{\b C}$ is a linear extension of $\scr B(D, \c F)$ and reciprocally.
This proves the claim.
\end{proof}

\begin{remark}
More generally, for a planar framed digraph $(D, \c F)$, the cliques of routes (not only the maximal ones) are in bijection with increasing maps $\c P \to [n]$ (not only the injective ones).
Said equivalently, the clique complex of the compatibility graph $\Gamma_{D, \c F}$ is isomorphic to the simplicial complex of increasing maps $\c P \to [n]$ (ordered by refinement).

As a consequence, the DKK triangulation of $\FlowPol$ associated to $\c F$ is combinatorially isomorphic to Stanley's triangulation of the order polytope $\pol[Ord]_{\scr B(D, \c F)}$.
See \cite[Section~3.2 \& Theorem~3.11]{MeszarosMoralesStricker-FlowPolytopesOderPolytopes} for more details.
\end{remark}

\begin{remark}
By construction, any clique of routes $\b C(\sigma)$ of a planar framed digraph $(D, \c F)$ contains exactly $n$ elements, where $n$ is the number of elements of $\scr B(D, \c F)$, \ie the number of regions (minus 1) of the planar drawing of $D$.
By Euler's formula, we get $n = a - v + 1$ where $v$ is the number of vertices of $D$ and $a$ its numbers of arcs: it does not depend on the framing $\c F$.
Since, by \Cref{prop:Planar:CliquesAreLinearExt}, all cliques of routes of $(D, \c F)$ are of the form $\b C(\sigma)$ for some $\sigma$, this yields another proof of \Cref{thm:CliquesHaveSameCardinal} for the case of planar framed digraphs.
\end{remark}

Given a base linear extension $\tau_\circ$, the \defn{set of inversions} of a linear extension $\sigma$ of $\c P$ is:
$\mathdefn{\inv(\sigma, \tau_\circ)} \eqdef \{(x, y)\in \c P^2 ~;~ \tau_\circ(x) < \tau_\circ(y) \text{ and } \sigma(x) > \sigma(y)\}$.
We compare two linear extensions $\sigma, \sigma'$ of $\c P$ with respect to the base linear extension $\tau_\circ$ by: $\mathdefn{\sigma \preceq \sigma'}$ if and only if $\inv(\sigma, \tau_\circ) \subseteq \inv(\sigma', \tau_\circ)$.
This defines the classical \defn{poset of linear extensions} of $\c P$ with respect to the base linear extension $\tau_\circ$, denoted $\mathdefn{\scr E(\c P, \tau_\circ)}$.
See \Cref{fig:PlanarFramedDigraph} (right) for an illustration, and Stanley's famous book \cite[Chapters~3.13~\&~3.15]{Stanley2012-EnumerativeCombinatorics} for the details.

For a linear extension $\sigma$, an \defn{exchangeable locus} is an element $x\in \c P$ such that for $y\in\c P$ with $\sigma(y) = \sigma(x) + 1$ (\ie $y = \sigma^{-1}(\sigma(x) + 1)$), the elements $x$ and $y$ are incomparable in $\c P$.
An exchangeable locus of $\sigma$ is an \defn{ascent} with respect to $\tau_\circ$ if moreover $\tau_\circ(x) < \tau_\circ(y)$, and it is a \defn{descent} otherwise.
In the poset $\scr E(\c P, \tau_\circ)$, a linear extension $\sigma$ is covered by one linear extension $\sigma^{(x)}$ per ascent $x$ of $\sigma$, defined as:
$$\left\{\begin{array}{ll}
\sigma^{(x)}(x) = \sigma(x) + 1 &, \\
\sigma^{(x)}(y) = \sigma(x) & \text{ with } y = \sigma^{-1}(\sigma(x) + 1),\\
\sigma^{(x)}(z) = \sigma(z) & \text{ if } z \notin\{x, y\}.
\end{array}\right.$$

We will define a ``natural'' linear extension of $\scr B(D, \c F)$ and use it to prove that framing lattices of planar framed digraphs are posets of linear extensions.
We first need the following lemma for our next definition.

\begin{lemma}\label{lem:Planar:CoverBubbleYieldsPath}
Let $B, B'$ be two bubbles such that $B\lessdot B'$ in a planar framed digraph $(D, \c F)$, then $B_+\cap B_-$ is a directed subpath of both $B_+$ and $B'_-$.
\end{lemma}

\begin{proof}
Let $\Lambda$ be a planar drawing of $(D, \c F)$.
Let $p$ (resp. $q$) be the first (resp. last) node of $B_+\cap B'_-$, and let $B_+(p, q)$ (resp. $B_-'(p, q)$) be the directed subpath of $B_+$ (resp. $B'_-$) from $p$ to $q$.
Let $\Delta$ be the union of the drawing of $B_+(p, q)$ and $B'_-(p, q)$ in $\Lambda$.
If $B_+(p, q)$ and $B'_-(p, q)$ do not coincide, then $\Delta$ is a closed curve, so $\R\ssm \Delta$ admits two connected components, in particular, a bounded one.
For all bubbles $W$ in this bounded component, we have $B\less W \less B'$, which contradicts $B\lessdot B'$.
Hence, $B_+(p, q)$ and $B'_-(p, q)$ coincide, which proves the claim.
\end{proof}

Consider a bubble $A$ of a planar framed digraph $(D, \c F)$ and two bubbles $B, B'$ such that $A\lessdot B$ and $A\lessdot B'$.
We say that $B$ is \defn{on the left} of $B'$ above $A$ if there is a directed path from some node of $A_+\cap B_-$ to some node of $A_+\cap B'_-$.
By \Cref{lem:Planar:CoverBubbleYieldsPath}, this is well-defined as it does not depend on the chosen nodes of $A_+\cap B_-$ and $A_+\cap B'_-$.
Moreover, this gives a total order on the upper cover of any bubble $B\in \scr B(D, \c F)$.

Besides, if both $B$ and $B'$ are minimal in $\scr B(D, \c F)$, we say that $B$ is on the left of $B'$ if there is a directed path from a node of $B_-$ to a node of $B'_-$.
Note that, since the union of $\bigcup_{B \in \min \scr B(D, \c F)} B_-$ is a route of $D$, this defines a total order on the minimal elements of $\scr B(D, \c F)$.

\begin{definition}
For a planar framed digraph $(D, \c F)$, as illustrated in \Cref{fig:PlanarFramedDigraph} (bottom left), its \defn{left-first ordering} on bubbles is the order where $B$ is smaller than $B'$ if either:
\begin{compactitem}
\item $B\less B'$, or
\item $B$ is on the left of $B'$ over some bubble $A$ or as minimal elements of $\scr B(D, \c F)$.
\end{compactitem}
Note that the left-first ordering is a well-defined total order which extends $\less$.
Hence, we denote $\mathdefn{\LeftFirstOrdering}$ the associated linear extension of $\scr B(D, \c F)$.
\end{definition}

We can finally state the main theorem of this section, namely \Cref{thmA}, which is illustrated in \Cref{fig:PlanarFramedDigraph}:

\begin{theorem}\label{thm:Planar:framinglatticeIsLinearExtPoset}
For a planar framed digraph $(D, \c F)$ we have the lattice isomorphism:
$$\framinglattice ~\simeq~ \scr E\bigl(\scr B(D, \c F),\, \LeftFirstOrdering\bigr) \,,$$
where the bijection is given in \Cref{prop:Planar:CliquesAreLinearExt}.
\end{theorem}

\begin{proof}
By \Cref{prop:Planar:CompatibleRoutesAreContainedIdeal}, the posets $\framinglattice$ and $\scr E\bigl(\scr B(D, \c F),\, \LeftFirstOrdering\bigr)$ have the same elements.
Moreover, their graph (\ie non-oriented Hasse diagrams) are the same:
Indeed, two linear extensions are adjacent if and only if they differ by a transposition in the ordering of two (incomparable) bubbles, if and only if the corresponding chains of ideals of bubbles $(\c I_1, \dots, \c I_n)$ and $(\c I'_1, \dots, \c I'_n)$ satisfy $\c I_j = \c I'_j$ except for one index $j_\circ$ for which $|\c I_{j_\circ}\ssm \c I'_{j_\circ}| = |\c I'_{j_\circ}\ssm \c I_{j_\circ}| = 1$.
The latter is equivalent to having the same properties for $(R(\c I_1), \dots, R(\c I_n))$ and $(R(\c I'_1), \dots, R(\c I'_n))$, which is the definition of two cliques being adjacent.

Consequently, it is enough to prove that our bijection sends the minimum of the lattice $\framinglattice$ onto the minimum of the poset $\scr E\bigl(\scr B(D, \c F),\, \LeftFirstOrdering\bigr)$.
The linear extension $\LeftFirstOrdering$ is the minimum of $\scr E\bigl(\scr B(D, \c F),\, \LeftFirstOrdering\bigr)$.
Suppose that there exists a linear extension $\sigma$ of $\scr B(D, \c F)$ such that $\b C(\sigma) \precdot \b C(\LeftFirstOrdering)$.
Then, there exists $R\in \b C(\sigma)$ and $S\in \b C(\LeftFirstOrdering)$ such that $R$ and $S$ are in conflict around $P = p\rightsquigarrow q$ with $\bigl(R \more_p^{\In} S$ and $R \less_q^{\Out} S\bigr)$.
Let $B$ and $B'$ be the corresponding exchanged bubbles, that is $\sigma(B) = \max\{\sigma(A) ~;~ A\in \c I(R)\}$ and $\LeftFirstOrdering(B') = \max\{\LeftFirstOrdering(A) ~;~ A\in \c I(S)\}$.
In particular, $B$ and $B'$ are incomparable.
By construction, following $S$, then $P$, then $R$ yields a directed path from $B_-$ to $B'_-$, so $B$ is on the left of $B'$, \ie $\LeftFirstOrdering(B) < \LeftFirstOrdering(B')$.
By definition of $B'$, this implies that $B \in \c I(S)$, yet $S$ intersects $B_-$ (not $B_+$), which is a contradiction.

Consequently, there are no $\b C(\sigma)$ with $\b C(\sigma) \precdot \b C(\LeftFirstOrdering)$:
equivalently, $\b C(\LeftFirstOrdering)$ is the minimum of $\framinglattice$.
This concludes the proof.
\end{proof}

\begin{remark}
In general, the poset of linear extensions $\scr E(\c P, \tau_\circ)$ is not a lattice.
For example, consider $\c P$ on $[4]$ with $1 \less 3$ and $2\less 4$: its poset of linear extensions with $\tau_\circ = 1234$ has two maxima, namely $1324$ and $2413$.
Here, we get for free that $\scr E\bigl(\scr B(D, \c F),\, \LeftFirstOrdering\bigr)$ since it is isomorphic (as a poset) to the lattice $\framinglattice$.
\end{remark}

\subsection{Contain a sub-lattice for each planar sub-framed digraph}\label{ssec:Planar:ContainSubLattices}

A \defn{sub-framed digraph} of a framed digraph $(D, \c F)$ is a sub-digraph $D'$ of $D$ together with the framing $\c F'$ induced on $D'$ by $\c F$, that is for arcs $j\alpha i$ and $k\beta i$ of $D'$, we have $j\alpha i\less_i^{\In} k\beta i$ in $\c F'$ if and only if the same holds in $\c F$ (and resp. for $\less_i^{\Out}$).

Note that if $(D, \c F)$ is a planar framed digraph, then all its sub-framed digraphs with a unique source and a unique sink are also planar: we call them \defn{planar sub-framed digraphs} of $(D, \c F)$.
Furthermore, for a sub-framed digraph $(D', \c F')$, and a bubble $B'$ of $D'$, we construct its \defn{refinement} in $D$ as $\mathdefn{\mathrm{ref}(B')} \eqdef \{B\in \scr B(D, \c F) ~;~ r(B)\subseteq r(B')\}$ where $r$ is the region defined by $B$ (remember that the region depends on the plane drawing $\Lambda$ but different plane drawings yield the same refinement).

Given a poset $\c P$, a partition $\c X = (X_1, \dots, X_r)$ of its elements, we denote $X_i \lesseq X_j$ if $x \less x'$ for some $x\in X_i$ and some $x'\in X_j$.
The partition $\c X$ is \defn{contractible} in $\c P$ if the transitive closure of $\lesseq$ on $\c X$ is anti-symmetric.
In this case, the associated \defn{quotient $\c P_{/ \c X}$} is the poset on $(X_1, \dots, X_r)$ ordered by $\lesseq$.
Note that this notion of quotient of poset does not carry a lot of structural information, \eg if $\c Q$ is a quotient of $\c P$ (as a poset) and both are lattices, then $\c Q$ is not necessarily a lattice-quotient of $\c P$.

\begin{proposition}\label{prop:Planar:RefinementOfBubbleIsContractible}
Let $(D', \c F')$ be a planar sub-framed digraph of a planar framed digraph $(D, \c F)$, then the partition given by the refinement, namely $\{\mathrm{ref}(B') ~;~ B'\in \scr B(D', \c F')\}$, is contractible in $\scr B(D, \c F)$, and the associated quotient is (isomorphic to) $\scr B(D', \c F')$.
\end{proposition}

\begin{proof}
For $B, B'\in \scr B(D', \c F')$, we have $\mathrm{ref}(B)\lesseq\mathrm{ref}(B')$ if and only if there exists $b \in \mathrm{ref}(B)$ and $b'\in \mathrm{ref}(B')$ such that $b\lesseq b'$ in $\scr B(D, \c F)$.
This is equivalent to the existence of an arc in $b^+\cap b'_-$.
Since $b^+\cap b_- \subseteq B_+\cap B_-$, this is equivalent to $B\lesseq B'$ in $\scr B(D', \c F')$.

Consequently, the relation $\lesseq$ on the partition $\{\mathrm{ref}(B') ~;~ B'\in \scr B(D', \c F')\}$ is the same as the relation $\lesseq$ on $\scr B(D', \c F')$.
By \Cref{lem:Planar:BubbleComparisionIsOkay}, the latter is a poset, so this partition is contractible in $\scr B(D, \c F)$ and the associated quotient is $\scr B(D', \c F')$.
\end{proof}

\begin{theorem}\label{thm:Planar:SubFramedDigraphYieldsSubframinglattice}
Let $(D', \c F')$ be a planar sub-framed digraph of a planar framed digraph $(D, \c F)$, then the framing lattice $\framinglattice[D'][\c F']$ is a sub-lattice of the framing lattice $\framinglattice$.
\end{theorem}

\begin{proof}
We will prove that $\scr E\bigl(\scr B(D', \c F'), \LeftFirstOrdering'\bigr)$ is a sub-lattice of $\scr E\bigl(\scr B(D, \c F), \LeftFirstOrdering\bigr)$, and use \Cref{thm:Planar:framinglatticeIsLinearExtPoset} to conclude.
To this end, we need an increasing injection $\scr E\bigl(\scr B(D', \c F'), \LeftFirstOrdering'\bigr) \hookrightarrow \scr E\bigl(\scr B(D, \c F), \LeftFirstOrdering\bigr)$, and prove that this is compatible with the meet and the join of the latter.

Note that, the left-first ordering $\LeftFirstOrdering$ of $(D, \c F)$ induces a total order on each $\mathrm{ref}(B')$ for any $B'\in \scr B(D', \c F')$.
We denote $\mathrm{ref}(B') = (b(B')_1, \dots, b(B')_{r_{B'}})$ the enumeration of $\mathrm{ref}(B')$ such that $\LeftFirstOrdering(b(B')_i) < \LeftFirstOrdering(b(B')_j)$ if $i < j$.
To an increasing sequence $\Sigma = (B'_1, \dots, B'_m)$ in $\scr B(D', \c F')$, we associate the following where we replace each $B'_i$ by its refinement in the order given by $\LeftFirstOrdering$:
$$\sigma \eqdef \bigl(b(B'_1)_1, \dots, b(B'_1)_{r(B'_1)},\, b(B'_2)_1, \dots, b(B'_2)_{r(B'_2)},\, \dots,\, b(B'_m)_1, \dots, b(B'_m)_{r(B'_m)}\bigr)$$

As $\scr B(D', \c F')$ is a quotient of $\scr B(D, \c F)$ by \Cref{prop:Planar:RefinementOfBubbleIsContractible}, and as $\LeftFirstOrdering$ is a linear extension of $\scr B(D, \c F)$, we get that $\sigma$ is increasing if $\Sigma$ is.
Hence, if $\Sigma$ is a linear extension of $\scr B(D', \c F')$, then $\sigma$ is a linear extension of $\scr B(D, \c F)$.

Moreover, as we have ordered each $b(B'_i)_1, \dots, b(B'_i)_{r(B'_i)}$ according to $\LeftFirstOrdering$, we get for all $i, j\in [m]$ and $k\in [r(B'_i)], \ell\in [r(B'_j)]$ that: $\bigl(b(B'_i)_k, b(B'_j)_{\ell}\bigr)$ is an inversion with respect to $\LeftFirstOrdering$ if and only if $(B'_i, B'_j)$ is an inversion with respect to $\LeftFirstOrdering'$.
Thus, if $\Sigma \preceq \Sigma'$ in $\scr E\bigl(\scr B(D', \c F'), \LeftFirstOrdering'\bigr)$, then $\sigma\preceq \sigma'$ in $\scr E\bigl(\scr B(D, \c F), \LeftFirstOrdering\bigr)$.
We have proven that $\scr E\bigl(\scr B(D', \c F'), \LeftFirstOrdering'\bigr)$ is isomorphic to a sub-poset of $\scr E\bigl(\scr B(D, \c F), \LeftFirstOrdering\bigr)$.
Since meet and joins of posets of linear extensions (when they exist) can be directly expressed in terms of inversion sets, we can replace ``sub-poset'' by ``sub-lattice''.
\end{proof}

\subsection{Cannot have pentagons and are SB-lattices}\label{ssec:Planar:NoPentagonsAndSBlattices}

\paragraph{Pentagons forbidden}

The following relies on a standard fact about posets of linear extensions when they are lattices.
It is illustrated in \Cref{fig:PlanarFramedDigraph} (right), and known in the folklore of framing lattices:
we give a thorough proof here.

\begin{theorem}\label{thm:Planar:FramingLatticeHasOnlySquareAndHexagons}
For a planar framed digraph $(D, \c F)$, the polygons of the framing lattice $\framinglattice$ are only squares and hexagons.
\end{theorem}

\begin{proof}
Up to duality, it is enough to prove it for bottom-rooted intervals of the form $[u, v\vee w]$ in $\framinglattice$ where $u \precdot v$ and $u\precdot w$ with $v\ne w$.

By \Cref{thm:Planar:framinglatticeIsLinearExtPoset}, we have that $\framinglattice \simeq \scr E(\scr B(D, \c F'), \LeftFirstOrdering)$.
Let $\sigma$ be a linear extension of $\scr B(D, \c F)$, and pick two ascents $B$ and $B'$ of $\sigma$ with respect to $\LeftFirstOrdering$, and let $\sigma^{(B)}$ and $\sigma^{(B')}$ be the associated 
linear extensions which cover $\sigma$.
We will suppose that $\sigma(B) < \sigma(B')$ in what follows.
We denote $C \eqdef \sigma^{-1}(\sigma(B) + 1)$, and $C' \eqdef \sigma^{-1}(\sigma(B') + 1)$, and distinguish two cases:
\begin{enumerate}[(i)]
\item If $\{B, C\}\cap\{B', C'\} = \emptyset$, then a quick scribble shows that $(\sigma^{(B)})^{(B')} = (\sigma^{(B')})^{(B)}$.
Moreover, we have $\sigma^{(B)}\vee\sigma^{(B')} = (\sigma^{(B)})^{(B')}$ by comparing the inversion sets. %
Hence, the interval $\bigl[\sigma,\, \sigma^{(B)}\vee\sigma^{(B')} \bigr]$ is a square.

\item If $\{B, C\}\cap\{B', C'\} \ne \emptyset$, then $C = B'$ since $\sigma(B) < \sigma(B')$ with $\sigma(C) = \sigma(B) + 1$ and $\sigma(C') = \sigma(B') + 1$ by assumption.
If $B$ and $C'$ are incomparable in $\scr B(D, \c F)$, then the three bubbles $B$, $B'$ and $C'$ form an anti-chain in $\scr B(D, \c F)$ of consecutive elements in $\sigma$.
The interval $\bigl[\sigma,\, \sigma^{(B)}\vee\sigma^{(B')} \bigr]$ is the hexagon formed by the six permutations of $B$, $B'$, $C'$, namely:
$\sigma \precdot \sigma^{(B)} \precdot (\sigma^{(B)})^{(B)} \precdot \bigl((\sigma^{(B)})^{(B)}\bigr)^{(B')} = \bigl((\sigma^{(B')})^{(B)}\bigr)^{(B)} \succdot (\sigma^{(B')})^{(B)} \succdot \sigma^{(B')} \succdot \sigma$.
Finally, if $B \less C'$ in $\scr B(D, \c F')$, then $\sigma^{(B)}$ and $\sigma^{(B')}$ have no join in $\scr E(\scr B(D, \c F), \LeftFirstOrdering)$ since such a join should contain the inversions $(B, B')$ and $(B', C')$ so also the inversion $(B, C')$ which $B\less C'$ forbids.
\end{enumerate}
Consequently, all polygons are squares or hexagons in $\framinglattice$.
\end{proof}

In particular, for a framing lattice to have a pentagon, a framed digraph cannot both have a planar drawing and admit a unique source and a unique sink:
it is impossible to merge both all the sources together and all the sinks together in \Cref{fig:Pentagon} (left) without violating planarity.

\begin{example}\label{exm:Planar:NegativeExample}
Except in trivial cases, since the following lattices contain pentagons, they are not framing lattices of any planar framed digraph.
We refer to \cite[Part 2]{CeballosVonBell-FramingLattice} for a proof that they are, however, framing lattices.
See also \Cref{exm:Planar:PositiveExample}.
\begin{compactitem}
\item the $s$-weak orders studied in \cite{CeballosPons2020--sWeakOrderAndSPermutahedra,TamayoJimenezThesis,CeballosPons2024--sWeakOrderI,CeballosPons2024--sWeakOrderII},
\item the Tamari lattices \cite{Tamari1951}, and their cousins, \eg $\nu$-Tamari lattices \cite{PrevilleRatelleViennot2017}, alt-$\nu$-Tamari lattices \cite{CheneviereCeballos2024-altNuTamari}, permutree lattices \cite{PilaudPons2018-Permutrees}, the Grid-Tamari lattices \cite{McConville2017-GridTamari},
\item the $\varepsilon$-cambrian lattices \cite{Pilaud2020-Cambrian},
\item the $\tau$-tilting lattices \cite{vonBellBraunETC2024}.
\end{compactitem}
\end{example}

\paragraph{SB-labeling for planar framed digraphs}

Let $\scr L$ be a lattice, and $E$ be the set of its cover relations.
An \defn{arc-labeling} is a function $\lambda : E\to X$, where $X$ is a set.
In the literature, the set of labels~$X$ may need some additional structure, depending on what it is used for.
Here, we care about SB-labeling, for which we only need to decide whether two labels are equal, rather than order them.

\begin{definition}[{\cite[Definition 3.4]{HershMeszaros2017-SBlabeling}}]\label{def:SBlabeling}
In a lattice $\scr L$, for two cover relations $x\precdot y$ and $x\precdot z$, we say that an interval $[x,\, y\vee z]$ is \defn{SB-labeled} by an arc-labeling $\lambda$ if both of the following hold:
\begin{compactenum}
\item[a.] $\lambda(x, y)\ne \lambda(x, z)$, and
\item[b.] for all saturated chains $x = x_0\precdot x_1\precdot \dots\precdot x_r = y\vee z$, the labels of the covering relations in the chains are exactly $\lambda(x, y)$ and $\lambda(x, z)$, \ie $\{\lambda(x_i, x_{i+1}) ~;~ i\in [r-1]\} = \{\lambda(x, y),\, \lambda(x, z)\}$.
\end{compactenum}

\noindent An arc-labeling $\lambda$ is a \defn{SB-labeling} of the lattice $\scr L$ if for all element $x$ and covering relations $x\precdot y$ and $x\precdot z$, the interval $[x,\, y\vee z]$ is SB-labeled by $\lambda$. 
\end{definition}

\begin{remark}
In the name SB-labeling, ``S'' stands for \emph{sphere}, and ``B'' for \emph{ball}.
This is justified by the fact that Hersh and M\'ez\'aros proved in \cite[Theorem~3.7]{HershMeszaros2017-SBlabeling} that if $\scr L$ admits a SB-labeling, then the order complex of each open interval of $\scr L$ is homotopy equivalent to either a ball or a sphere of some dimension.
We will discuss later, in \Cref{sec:SB}, this result in the context of framing lattices (not necessarily planar ones).
\end{remark}

For a polygonal lattice $\scr L$, it is immediate to see that, if an arc-labeling $\lambda$ satisfies the above properties a. and b. in all bottom-rooted polygons of $\scr L$, then $\lambda$ is a SB-labeling of $\scr L$.

We can describe a SB-labeling for planar framed digraphs:
it directly follows from posets of linear extensions.
To a cover relation $\sigma \precdot \sigma^{(x)}$ in a poset of linear extensions $\scr E(\c P, \tau_\circ)$, where $x\in \c P$ is an ascent of $\sigma$,
we associate $\mathdefn{\lambda(\sigma, \sigma')} \eqdef x$.
This yields a SB-labeling for the polygons of any poset of linear extensions:
we give the proof in the case of planar framing lattices.
See \Cref{fig:PlanarFramedDigraph} (right) for an illustration: each cover relation of the drawn framing lattice is colored according to the value $\lambda(\sigma, \sigma')$, \eg \textcolor{red}{red} for $\lambda(\sigma, \sigma') = 8$.

\begin{theorem}\label{thm:Planar:FramingLatticeAreSB}
For a planar framed digraph $(D, \c F)$, the framing lattice $\framinglattice$ is a SB-lattice.
The labeling $\lambda$ defined above provides a SB-labeling.
\end{theorem}

\begin{proof}
By \Cref{thm:Planar:FramingLatticeHasOnlySquareAndHexagons},
the framing lattice $\framinglattice \simeq \scr E(\scr B(D, \c F), \LeftFirstOrdering)$ has only squares and hexagons whose maximal chains are of the form:
$\sigma \precdot \sigma^{(B)} \precdot \sigma^{(B)}\vee\sigma^{(B')} = (\sigma^{(B)})^{(B')} \succdot \sigma^{(B')} \succdot \sigma$ for the squares, and
$\sigma \precdot \sigma^{(B)} \precdot (\sigma^{(B)})^{(B)} \precdot \bigl((\sigma^{(B)})^{(B)}\bigr)^{(B')} = \bigl((\sigma^{(B')})^{(B)}\bigr)^{(B)} \succdot (\sigma^{(B')})^{(B)} \succdot \sigma^{(B')} \succdot \sigma$ for the hexagons.
Consequently, labeling by $\lambda(\sigma, \sigma^{(B)}) = B$, we get precisely a SB-labeling:
for each (up to symmetry, bottom-rooted) polygon, the labels of the two generating cover relations are different, and the labels appearing along the two maximal chains are exactly those of these two cover relations.
\end{proof}

\subsection{Have an explicit M\"obius function}\label{ssec:Planar:MoebiusFunctions}

SB-lattices have a well-behaved M\"obius function.
For a partially ordered set $\scr L$, the \defn{M\"obius function} $\mathdefn{\mu} : \scr L^2 \to \Z$ is the unique function satisfying $\mu(x, x) = 1$, and $\sum_{x\preceq z\preceq y} \mu(x, z) = 0$ for all $x \ne y\in \scr L$.
Notably, Hersh and M\'ez\'aros proved that the M\"obius function of a SB-lattice is easy to compute.

\begin{theorem}[{\cite[Theorem~3.7]{HershMeszaros2017-SBlabeling}}]\label{thm:MoebiusSBlattices}
If $\scr L$ is a SB-lattice, then the order complex of each open interval is homotopy equivalent to a ball or a sphere of some dimension.
More precisely, the order complex of the open interval $]u, v[$ is homotopy equivalent to a sphere if and only if $v$ is a join of atoms of the interval, in which case it is a sphere $S^{d-2}$ where $d$ is the number of atoms in the interval.

In particular, the M\"obius function of an interval is $0$ (resp. $(-1)^d$) if the open interval is homotopy equivalent to a ball (resp. to a sphere of dimension $d$).
\end{theorem}

Thanks to \Cref{thm:Planar:FramingLatticeAreSB}, we can apply the above to the framing lattices of a planar framed digraph $(D, \c F)$:
for any two cliques of routes $\b C$ and $\b C'$, if they are comparable in $\framinglattice$, then $\mu(\b C, \b C') \in \{-1, 0, +1\}$.
In particular, we can easily express the M\"obius function of the whole lattice.

\begin{figure}
    \centering
    \includegraphics[width=\linewidth]{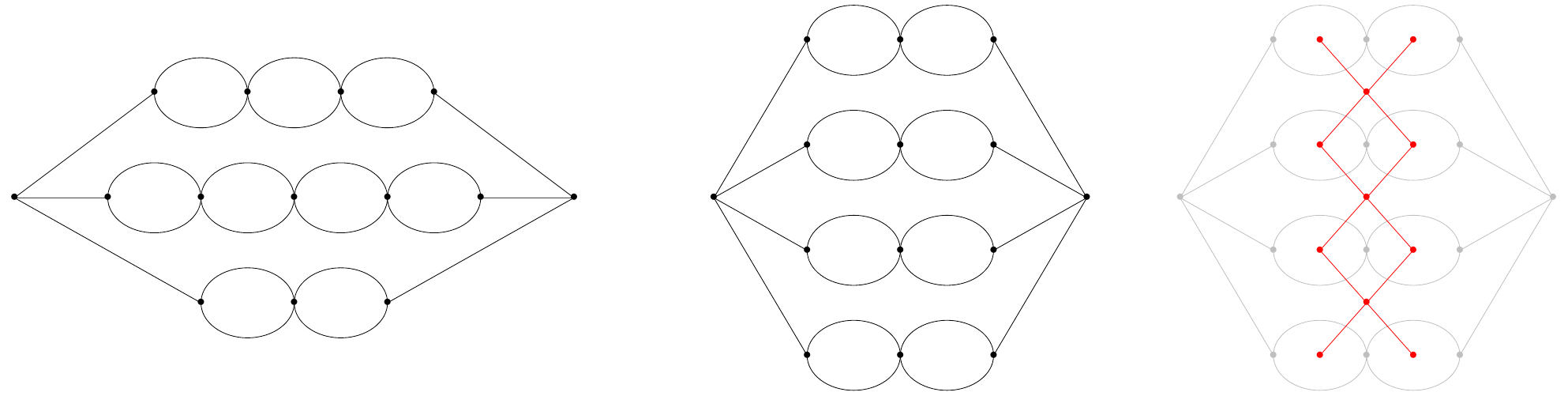}
    \caption[Hyper-Orugas.]{
    (Left) The hyper-oruga $\oruga_{(2, 4, 3)}$.
    Even though we should represent all the vertices on the same horizontal line, we draw as done for readability.
    (Middle) The hyper-oruga $\oruga_{(2, 2, 2, 2)}$.
    (Right) The poset of bubbles of $\oruga_{(2, 2, 2, 2)}$ has $2^4$ linear extensions and its poset of linear extensions is $\c Bool_4$.
    }
    \label{fig:HyperOruga}
\end{figure}

\begin{figure}[htbp]
    \centering
    \includegraphics[width=0.75\linewidth]{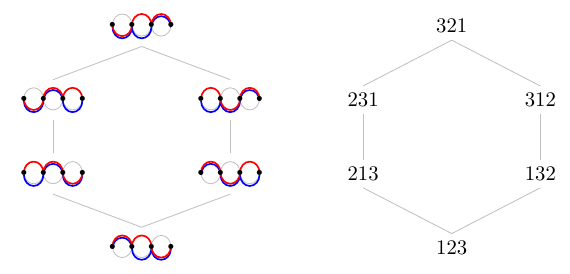}
    \caption[The framing lattice of $\oruga_3$.]{The framing lattice of $\oruga_3$ (left) is isomorphic to the $3^{\text{th}}$ weak order (right), as it is the poset of linear extensions of an anti-chain of size $3$.
    In each clique of routes, the two universal routes (\ie routes that are compatible with all other routes) are not drawn.
    }
    \label{fig:S3}
\end{figure}

We first describe some specific planar framed digraphs which we will need to exclude in our upcoming theorem.
Recall that for $n \geq 1$, the \defn{$n^{\text{th}}$ oruga}, as introduced by \cite{DLeonMoralesPhilippeTamayoYip2024-RealizationSPermutahedron} and illustrated in \Cref{fig:Oruga3} (leftmost), \ref{fig:S3} (left) and \ref{sfig:S4} (left), is the framed digraph $\mathdefn{\oruga_n} = (D, \c F)$ where the directed graph $D$ is on the node set $[n+1]$ with directed arcs $(i, i+1, i)$ and $(i, i+1, -i)$ for each $i\in [n]$, and is endowed with its arc-induced framing $\c F$.
The $n^{\text{th}}$ oruga is a planar framed digraph, see \Cref{fig:Oruga3} (left) for a plane realization for $n = 3$, and its framing lattice is an $n^{\text{th}}$ weak order, see \cite[Example~1.2.4]{CeballosVonBell-FramingLattice}.
Besides, recall from \Cref{exm:Planar:DisjointUnion} that the disjoint union of two planar framed digraphs together with a unique artificial source and a unique artificial sink is a planar framed digraph, denoted $\mathdefn{(D, \c F)\sqcup (D', \c F')}$ when $(D, \c F)$ comes before $(D', \c F')$.
It satisfies:
$$\scr L\bigl((D, \c F)\sqcup (D', \c F')\bigr) = \framinglattice \times \framinglattice[D'][\c F']$$
For $\b n = (n_1, \dots, n_r)$, we define the \mathdefn{hyper-oruga} (not to be confused with the \emph{multi-oruga} depited in \Cref{sfig:MultiOruga}, nor with the \emph{$\b s$-oruga} which is the main object of \cite{DLeonMoralesPhilippeTamayoYip2024-RealizationSPermutahedron,PilaudPhilippe2024--GeometricRealizationsSWeakOrder}) as $\mathdefn{\oruga_{\b n}} \eqdef \oruga_{n_1} \sqcup \oruga_{n_2} \sqcup \dots \sqcup \oruga_{n_r}$, see \Cref{fig:HyperOruga}.
This is a planar graph whose framing lattice is a product of the corresponding weak orders\footnote{We chose to not use the notation $\bigsqcup_{k=1}^r \oruga_{n_s}$ since, even though the framing lattice does not depend on the ordering in which the disjoint union is performed, the actual planar framed digraph does depend on this ordering.}.

\begin{example}\label{exm:HyperOrugaBooleanLattice}
For $\b n = (2, 2, \dots, 2)$ of length $r$, the framing lattice of the associated hyper-oruga $\oruga_{\b n}$ is the $r^{\text{th}}$ boolean lattice $\c Bool_r$, see \Cref{fig:HyperOruga} (middle and right).
Indeed, the $2^{\text{nd}}$ weak order is a chain on $2$ elements, and a product of $r$ chains of $2$ elements is the $r^{\text{th}}$ Boolean lattice.
\end{example}

\begin{proposition}\label{prop:Planar:CoversAndIncomparableImpliesHyperOruga}
The planar framed digraph $(D, \c F)$ is a hyper-oruga if and only if there are no three bubbles $A$, $A'$ and $B$ such that $A \lessdot A'$ and $B$ is incomparable to both $A$ and $A'$ in $\scr B(D, \c F)$.
\end{proposition}

\begin{figure}[t]
    \centering
    \includegraphics[width=0.45\linewidth]{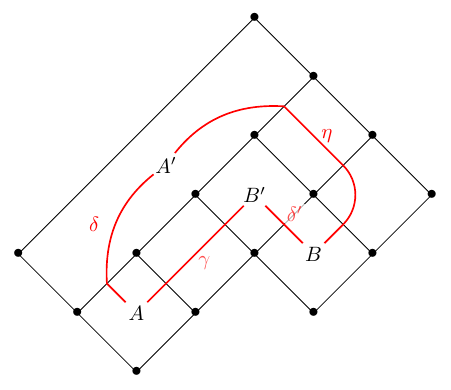}
    \caption{Illustration for the proof of \Cref{prop:Planar:CoversAndIncomparableImpliesHyperOruga}}
    \label{fig:ProofHyperOrugaCharacterization}
\end{figure}

\begin{proof}
The poset of bubbles of $\oruga_n$ is an anti-chain of length $n$, which in particular satisfies the claimed condition since there is no cover relation.
For two planar framed digraphs $(D, \c F)$ and $(D', \c, F')$, the bubbles of $(D, \c F)\sqcup (D', \c F')$ are the bubbles of $(D, \c F)$ together with the bubbles of $(D', \c F')$ and one additional bubble $M$:
the poset of bubbles of $(D, \c F)\sqcup (D', \c F')$ is obtained by setting $B \less M$ for all $B\in \scr B(D, \c F)$, and $M\less B'$ for all $B'\in \scr B(D', \c F')$, and $A\less B$ for any $A, B\in \scr B(D, \c F)$ and any $A, B\in \scr B(D, \c F')$.
Therefore, the poset of bubbles of hyper-orugas satisfies the claimed condition.

Reciprocally, let $(D, \c F)$ be a planar framed digraph where there are no three bubbles $A$, $A'$ and $B$ such that $A\lessdot A'$ and $B$ is incomparable with both $A$ and $A'$.
Consider four different bubbles $A, A', B, B'$ with $A\lessdot A'$, $B\lessdot B'$, and $A$ and $B$ are incomparable.
Due to the condition, we have $A\less B'$ and $B \less A'$.
Since $A\lessdot A'$ and $B\lessdot B'$ are cover relations, we deduce that $B$ and $B'$ are incomparable.
We are going to prove that planarity forbids this.
Since $A \less B'$, there exists $A = C^{(0)} \lessdot \dots \lessdot C^{(m)} = B'$, \ie there exists arcs $\alpha_0, \dots, \alpha_{m-1}$ such that $\alpha_i \in C^{(i)}_+\cap C^{(i+1)}_-$.
Fix a plane drawing $\Lambda$ of $(D, \c F)$.
Let $\b x\in\R^2$ (resp. $\b y'\in \R^2$) be a point inside the drawing of $A$ (resp. of $B'$): one can draw a curve $\gamma$ from $\b x$ to $\b y'$ which intersects the drawing of each $\alpha_i$ in their interior.
Symmetrically, let $\eta$ be a curve from $\b y\in \R^2$ inside $B$ to $\b x'\in \R^2$ inside $A'$ that intersects edges $\beta_i \in D^{(i)}_+ \cap D^{(i+1)}_-$ where $B = D^{(1)}\lessdot \dots \lessdot D^{(s)} = A'$.
The curves $\gamma$ and $\eta$ cannot intersect; otherwise, their intersection point would lie inside some bubble $C^{(j)}$ and inside some bubble $D^{(k)}$, so $C^{(j)} = D^{(k)}$, and $A \less C^{(j)} \less A'$ which contradicts the cover relation $A \lessdot A'$.
Now consider a curve $\delta$ from $\b x$ to $\b x'$ (resp. $\delta'$ from $\b y$ to $\b y'$) through an arc in $A_+\cap A'_-$ (resp. in $B_+\cap B_-$).
The union $\gamma\cup\delta'$ and the union $\delta\cup\eta$ do not intersect in their interior.
Thus one is ``nested under'' the other, say $\delta\cup\eta$ is nested under $\gamma\cup\delta'$, meaning that the bounded region defined by the loop $\delta\cup\eta\cup\gamma\cup\delta'$ contains (a point of) one of the arcs of $B'_+$ and (a point of) one of the arcs of $A'_-$, as in \Cref{fig:ProofHyperOrugaCharacterization}.
However, this implies that $B' \less D^{(k)}$ for some $k$, which yields $B'\less A'$: a contradiction.
Consequently, there are no four different bubbles with $A\lessdot A'$, $B\lessdot B'$ and $A$ and $B$ incomparable.

Hence, by symmetry, for every anti-chain of bubbles, if one of them is covered by (resp. covers) another bubble, then all of them are covered by (resp. covers) the same unique bubble.
A quick induction on the anti-chains of $\scr B(D, \c F)$, starting by its minima, shows that this poset of bubbles is isomorphic to that of a hyper-oruga.
By duality, $(D, \c F)$ is a hyper-oruga.
\end{proof}

We now prove that the M\"obius function of (the maximal interval of) a framing lattice of a planar framed digraph is $0$ except for hyper-orugas, \eg it is $0$ for the example of \Cref{fig:PlanarFramedDigraph}.

\begin{theorem}\label{thm:Planar:MobiusFullLattice}
For a planar framed digraph $(D, \c F)$, let $\b C_\circ$ (resp. $\b C^\circ$) be its minimal (resp. maximal) clique of routes, and $\mu$ the M\"obius function of its framing lattice $\framinglattice$.
We have:
\begin{compactitem}
\item $\mu(\b C_\circ, \b C^\circ) = +1$ if and only if $(D, \c F)$ is a hyper-oruga $\oruga_{\b n}$ with $\sum_{k=1}^r n_k$ odd,
\item $\mu(\b C_\circ, \b C^\circ) = -1$ if and only if $(D, \c F)$ is a hyper-oruga $\oruga_{\b n}$ with $\sum_{k=1}^r n_k$ even,
\item $\mu(\b C_\circ, \b C^\circ) = 0$ otherwise.
\end{compactitem}
\end{theorem}

\begin{proof}
First, note that if $(D, \c F) = \oruga_n$, then $\mu(\b C_\circ, \b C^\circ) = (-1)^n$ because it is the M\"obius function of the $n^{\text{th}}$ weak order (one can recover this result noting that the $n^{\text{th}}$ weak order is the vertex-edge graph of the $n$-dimensional permutahedron: the M\"obius function of the $n^{\text{th}}$ weak order is the Euler characteristic of the $n$-dimensional permutahedron, \ie $(-1)^n$).
As the M\"obius function of a product of lattices is the product of their M\"obius functions, the case of hyper-orugas follows immediately.

It remains to prove that if $\mu(\b C_\circ, \b C^\circ) \ne 0$, then $(D, \c F)$ is a hyper-oruga.

Let $(D, \c F)$ be a planar framed digraph with $\mu(\b C_\circ, \b C^\circ) \ne 0$.
By \Cref{thm:Planar:framinglatticeIsLinearExtPoset}, we have $\framinglattice \simeq \scr E(\scr B(D, \c F), \LeftFirstOrdering)$, we know that $\LeftFirstOrdering$ is sent bijectively to $\b C_\circ$, and let $\tau^\circ$ be the image of $\b C^\circ$ under this bijection.
By \cite[Thm.~3.7]{HershMeszaros2017-SBlabeling}, since $\mu(\LeftFirstOrdering, \tau^\circ) \ne 0$, the linear extension $\tau^\circ$ is the join of the linear extensions covering $\LeftFirstOrdering$ in  $\scr E(\scr B(D, \c F), \LeftFirstOrdering)$.

Suppose that there is a cover relation $A \lessdot A'$ in $\scr B(D,\c F)$, and some bubble $B$ incomparable with both $A$ and $A'$.
Without loss of generality, we can suppose that $\LeftFirstOrdering(A) < \LeftFirstOrdering(B)$.
In particular, by construction of $\LeftFirstOrdering$, we get $\LeftFirstOrdering(A) < \LeftFirstOrdering(A') < \LeftFirstOrdering(B)$.
If $(X, Y)$ is an inversion of $\tau^\circ$, then there exists $(X_0, X_1), \dots, (X_{s-1}, X_s)$ with $X_0 = X$ and $X_s = Y$ such that each $(X_i, X_{i+1})$ is an inversion of some linear extension covering $\LeftFirstOrdering$, \ie $\LeftFirstOrdering(X_{i+1}) = \LeftFirstOrdering(X_i) + 1$ and $X_i$ and $X_{i+1}$ are incomparable in $\scr B(D, \c F)$.
But since $A\lessdot A'$, it is impossible that $(A, A')$ is an inversion of $\tau^\circ$ (otherwise, $\tau^\circ$ would not be a linear extension of $\scr B(D, \c F)$).
However, if $(A, B)$ is an inversion of $\tau^\circ$, then so is $(A, A')$ because $\LeftFirstOrdering(A) < \LeftFirstOrdering(A') < \LeftFirstOrdering(B)$.
By contradiction, we deduce that there are no bubbles $A$, $A'$, and $B$ such that $A \lessdot A'$, and $B$ incomparable with both $A$ and $A'$.
By \Cref{prop:Planar:CoversAndIncomparableImpliesHyperOruga}, we deduce that $(D, \c F)$ is a hyper-oruga.
\end{proof}

\section{Framing lattices are SB-lattices}\label{sec:SB}

We refer to \Cref{def:SBlabeling} and the surrounding paragraph for the notions related to SB-labeling and for the case of planar framed digraphs.
Recall that, for a polygonal lattice $\scr L$, it is immediate to see that, if an arc-labeling $\lambda$ satisfies properties a. and b. of \Cref{def:SBlabeling} in all bottom-rooted polygons of $\scr L$, then $\lambda$ is a SB-labeling of $\scr L$.

\begin{definition}
For a framed digraph $(D, \c F)$, and a covering relation between cliques of routes $\b C_1 \precdot \b C_2$, let $\kappa_j$ be the right corner of the brick $\b C_1\dag \b C_2$.
We define the edge-labeling $\mathdefn{\lambda^{D, \c F}}$ by:
$$\lambda^{D, \c F}(\b C_1, \b C_2) \eqdef \kappa_j$$
\end{definition}

\begin{remark}
The edge-labeling $\lambda^{D, \c F}$ does not exactly specify to the SB-labeling we used in \Cref{thm:Planar:FramingLatticeAreSB}.
Indeed, in \Cref{ssec:Planar:NoPentagonsAndSBlattices} we relied heavily on the underlying poset of bubbles, which does not exist in the general case.
However, in a planar framed digraph, a cover relation $\b C_1 \precdot \b C_2$ between cliques of routes (\ie linear extensions) defines two exchanged bubbles $B_1$ and $B_2$ which are incomparable in the poset of bubbles and $\LeftFirstOrdering(B_1) < \LeftFirstOrdering(B_2)$:
the right corner of the brick $\b C_1 \dag \b C_2$ is the starting corner of $B_2$.

For the general case, we rely on the combinatorial description of exchange pairs of routes for each polygonal interval of $\framinglattice$ given in \Cref{thm:Square,thm:Pentagon,thm:Hexagon}.
\end{remark}

\begin{theorem}\label{thm:lambdaIsSBLabelling}
The edge-labeling $\lambda^{D, \c F}$ is a SB-labeling of the framing lattice $\scr L(D, \c F)$.
\end{theorem}

\begin{proof}
Let $\b C_1, \b C_2, \b C_2'$ be three maximal cliques with cover relations $\b C_1 \precdot \b C_2$ and $\b C_1 \precdot \b C_2'$. We denote $\b C_{\max} = \b C_2\vee \b C_2'$.
By \Cref{thm:Polygonalityframinglattices}, there are 3 possibilities: the interval $[\b C_1, \b C_{\max}]$ is either a square, a pentagon, or a hexagon.
For the rest of the proof, we denote the corners $\kappa_j \eqdef \lambda^{D, \c F}(\b C_1, \b C_2)$ and $\kappa_q \eqdef \lambda^{D, \c F}(\b C_1, \b C_2')$.
\begin{compactenum}
\item If the interval $[\b C_1, \b C_{\max}]$ is a square, then by \Cref{thm:Square}~$(iv)$, we have:
$\kappa_j \neq \kappa_q$, and
$\lambda^{D, \c F}(\b C_2, \b C_{\max}) = \kappa_q$
and $\lambda^{D, \c F}(\b C_2', \b C_{\max}) = \kappa_j$.

\item If the interval $[\b C_1, \b C_{\max}]$ is a pentagon, we can assume its saturated chain of length 4 is $\b C_1 \precdot \b C_2' \precdot \b C_3' \precdot \b C_{\max}$. By \Cref{thm:Pentagon}~$(iv)$ we have (up to symmetry):
$\kappa_j \neq \kappa_q$, and
$\lambda^{D, \c F}(\b C_2', \b C_3') = \lambda^{D, \c F}(\b C_2, \b C_{\max}) = \kappa_q$ and
$\lambda^{D, \c F}(\b C_3', \b C_{\max}) = \kappa_j$.

\item If the interval $[\b C_1, \b C_{\max}]$ is a hexagon, we denote its saturated chains by $\b C_1 \precdot \b C_2 \precdot \b C_3 \precdot \b C_{\max}$ and $\b C_1\precdot\b C_2' \precdot \b C_3' \precdot \b C_{\max}$. By \Cref{thm:Hexagon}~$(iv)$ we have, up to renaming:
$\kappa_j \neq \kappa_q$, and
$\lambda^{D, \c F}(\b C_2, \b C_3) = \lambda^{D, \c F}(\b C_2', \b C_3') = \lambda^{D, \c F}(\b C_3, \b C_{\max}) = \kappa_q$ and
$\lambda^{D, \c F}(\b C_3', \b C_{\max}) = \kappa_j$
\end{compactenum}
Hence, in each case, the 2 saturated chains of the interval $[\b C_1, \b C_{\max}]$ are labeled exactly by $\kappa_j$ and $\kappa_q$, so $\lambda^{D, \c F}$ is a SB-labelling of the interval $[\b C_1, \b C_{\max}]$ by \Cref{def:SBlabeling}.
It follows that $\lambda^{D, \c F}$ is a SB-labeling of $\framinglattice$.
\end{proof}

A lattice that admits a SB-labeling is called a \defn{SB-lattice}.
We now prove \Cref{thmB}.

\begin{corollary}\label{cor:MainSBlabeling}
Framing lattices are SB-lattices.
\end{corollary}

\begin{proof}
Direct reformulation of \Cref{thm:lambdaIsSBLabelling}.
\end{proof}

We apply Hersh--M\'ez\'aros \cite[Thm~3.7]{HershMeszaros2017-SBlabeling} to discuss the M\"obius function of framing lattices.

\begin{corollary}\label{cor:MoebiusFunctionframinglattice}
Let $(D, \c F)$ be a framed digraph, with two cliques of routes $\b C, \b C'$, satisfying $\b C\preceq \b C'$, then $\mu(\b C, \b C') \in \{-1, 0, +1\}$.
\end{corollary}

\begin{proof}
Direct application of \Cref{cor:MainSBlabeling,thm:MoebiusSBlattices}.
\end{proof}

\begin{example}
For the hexagon of \Cref{fig:Hexagon} (right), the M\"obius function satisfies
$\mu(\b C_1, \b C_1) = 1$,
$\mu(\b C_1, \b C_2) = \mu(\b C_1, \b C_3) = -1$,
$\mu(\b C_1, \b C_4) = \mu(\b C_1, \b C_5) = 0$, and
$\mu(\b C_1, \b C_6) = 1$.
In particular, the order complex of the open interval $]\b C_1, \b C_6[$ is composed of two disjoint segments: it is homotopy equivalent to $S^0$ (\ie two disjoint points).
\end{example}

\section{A non-framing quotient of \texorpdfstring{$\mathfrak{S}_4$}{S4}}\label{sec:NonFramingQuotient}

In this section, we answer negatively Question 1.6.1 of \cite{CeballosVonBell-FramingLattice}, \ie we prove \Cref{thmC}.
The proof again relies on \Cref{thm:Square,thm:Pentagon,thm:Hexagon} and the existence of subgraphs in $(D, \c F)$ that they allow to deduce from the existence of a sub-poset in a framing lattice $\framinglattice$.
We go one step further than these theorems by considering two intersecting intervals, and wondering which subgraph is forced to exist in $(D, \c F)$ to guarantee these two intervals to exist in $\framinglattice$.

\medskip

For $n \geq 1$, recall that the $n^{\text{th}}$ oruga is defined in \Cref{ssec:Planar:MoebiusFunctions}, see \Cref{fig:Oruga3} (leftmost), \ref{fig:S3} (left) and \ref{sfig:S4} (left).
As discussed in \cite[Example~1.2.4]{CeballosVonBell-FramingLattice} and in \Cref{ssec:Planar:MoebiusFunctions}, the framing lattice of $\oruga_n$ is isomorphic to the famous weak order $\mathdefn{\mathfrak{S}_n}$ because it is isomorphic to the poset of linear extensions of an anti-chain of cardinal $n$ (by \Cref{thm:Planar:framinglatticeIsLinearExtPoset}).
We will consider one specific quotient of $\mathfrak{S}_4$, the \emph{PH-quotient} shown in \Cref{sfig:PH_quotient}, and show that it is isomorphic to a subposet of every framing lattice having a pentagon and a hexagon sharing a common cover relation.
Hence, by constructing a lattice quotient $\mathfrak{L}$ of $\mathfrak{S}_4$ with such intersecting polygons but with less elements than the PH-quotient, as in \Cref{fig:S4_non_framing_quotient}, we will guarantee that $\mathfrak{L}$ is not a framing lattice.

\begin{figure}[h]
    \centering
    \includegraphics[width=0.99\linewidth]{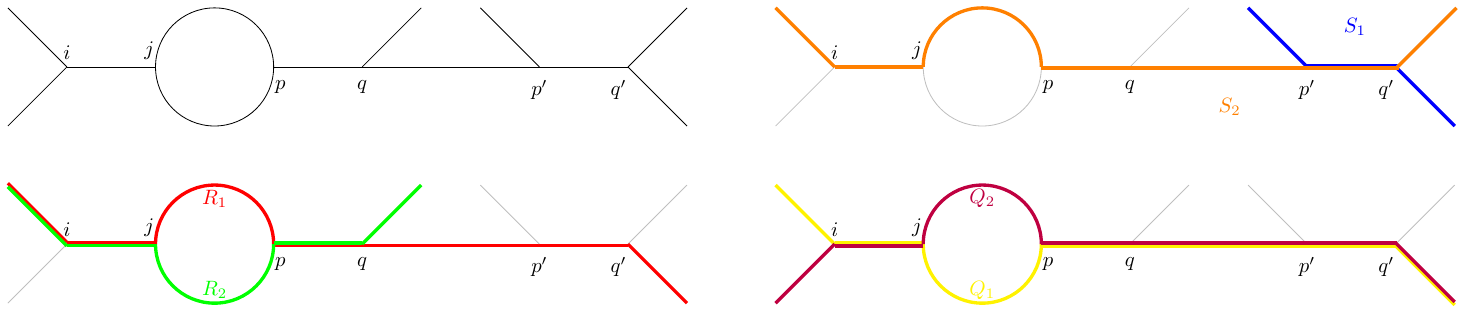}
    \caption[The framed digraph $\delta_{PH}$.]{
    The framed digraph $\delta_{PH}$ (top left) and the routes $R_1$, $R_2$ (bottom left), $S_1$, $R_2$ (top right), and $Q_1$, $Q_2$ (bottom right) involved in the proof of \Cref{prop:PentagonHexagon}.
    }
    \label{fig:PHquotient_FramedDigraph}
\end{figure}

\begin{figure}
\begin{subfigure}{1\textwidth}
    \includegraphics[width=\textwidth]{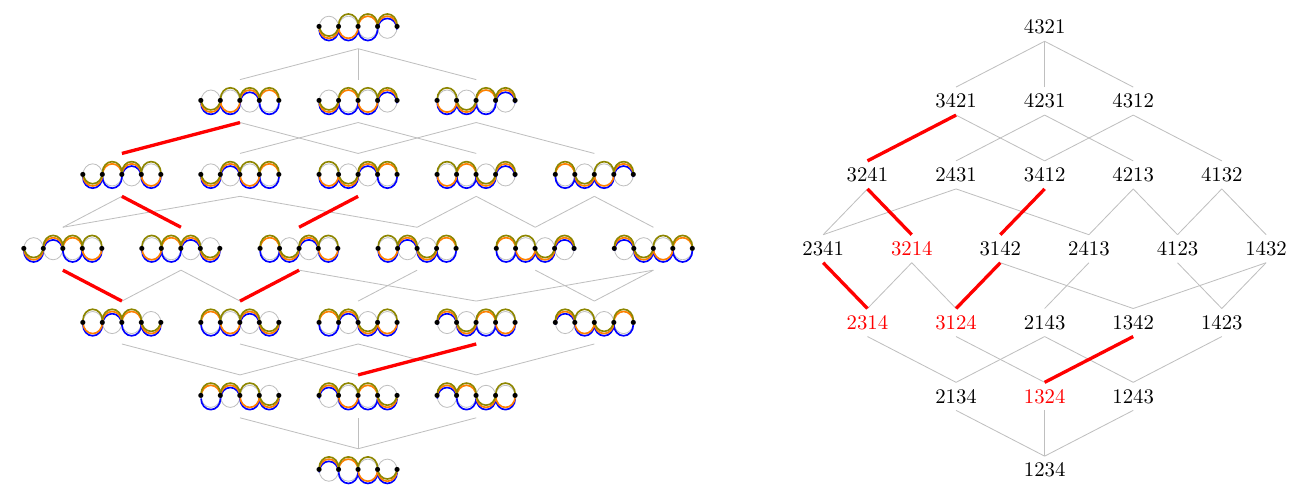}
    \caption{The weak order $\mathfrak{S}_4$ as the framing lattice of $\oruga_4$ (left) and as a lattice of permutations (right).
    In each clique of routes, the two universal routes (\ie routes that are compatible with all other routes) are not drawn.
    Contracting the colored cover relations yields the PH-quotient: one can check that contracting colored cover relations indeed induces a lattice congruence, see for instance Reading \cite[Section~5]{Reading201-ShardIntersectionOrder} for a method to do so.
    }
    \label{sfig:S4}
\end{subfigure}
\begin{subfigure}{1\textwidth}
    \includegraphics[width=\textwidth]{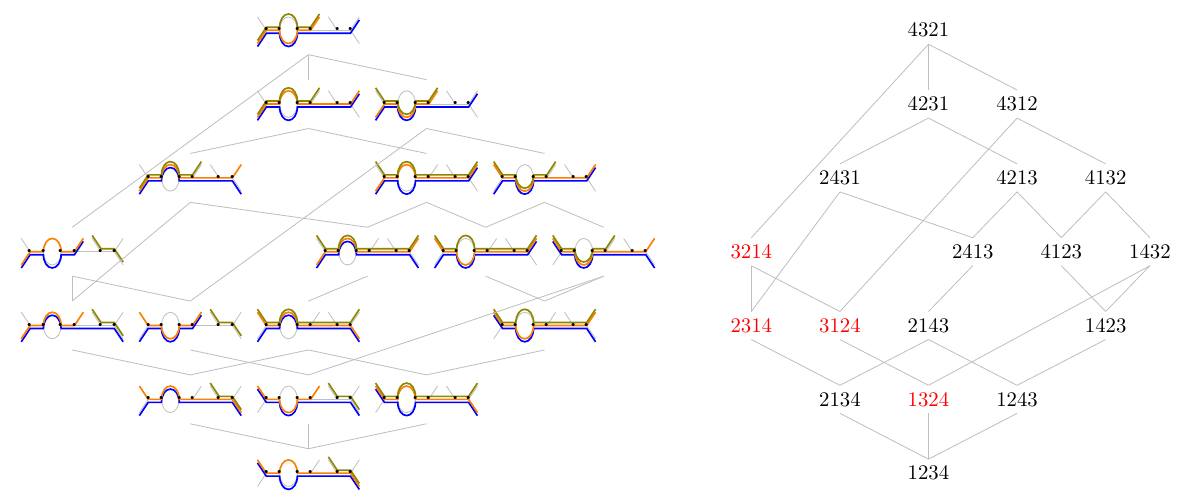}
    \caption{The PH-quotient as the framing lattice of $(\delta_{PH}, \c F_{PH})$ (left) and as a lattice of permutations (right).
    In each clique of routes, the three universal routes are not drawn.
    The PH-quotient has $18$ elements.
    Contrary to \Cref{sfig:S4}, it is impossible to maintain a consistent color coding of the cliques of routes of $(\delta_{PH}, \c F_{PH})$ due to its non-planarity (\ie due to pentagons):
    for example, the route colored in \textcolor{orange}{orange} in the clique associated to $3214$ needs to be colored in \textcolor{olive}{olive} in the clique associated to $4321$ due to the coloring of the routes in the other cliques.
    \vspace{-0.75cm}}
    \label{sfig:PH_quotient}
\end{subfigure}
    \caption{The PH-quotient is the framing lattice $\framinglattice[\delta_{PH}][\c F_{PH}]$ and a lattice quotient of $\mathfrak{S}_4$.
    }
    \label{fig:Ph_quotient_two_versions}
\end{figure}

\begin{figure}
    \centering
    \includegraphics[width=\linewidth]{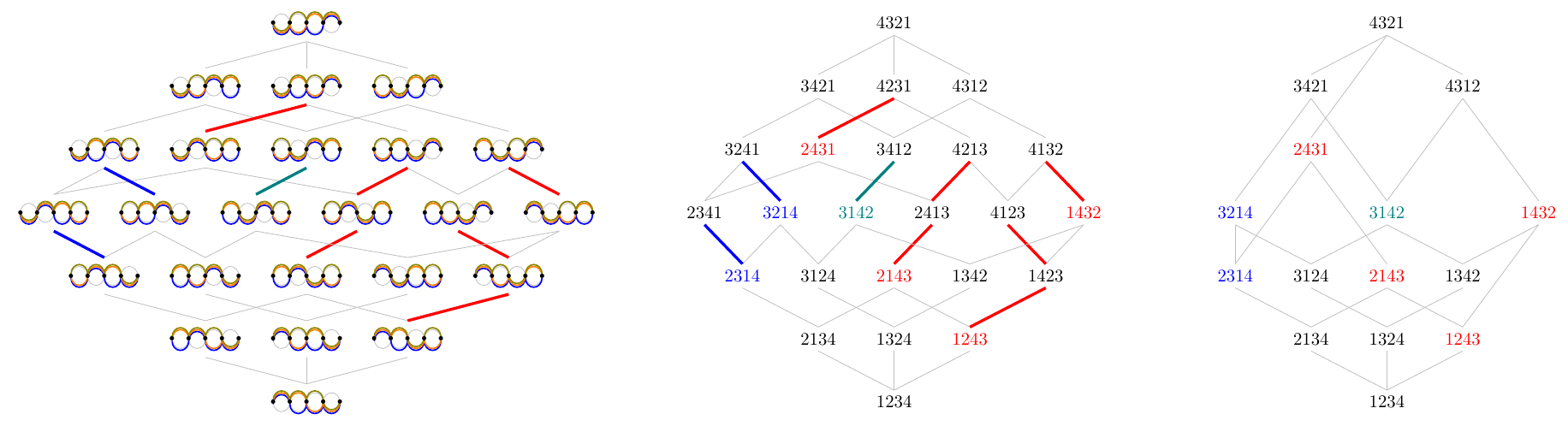}
    \caption[The lattice $\mathfrak{S}_4$ as the framing lattice of $\oruga_3$ and a non-framing quotient of $\mathfrak{S}_4$]{
    The lattice $\mathfrak{S}_4$ is drawn as the framing lattice of $\oruga_3$ (left) and as a lattice of permutations (middle):
    one can check that colored cover relations indeed induce a lattice congruence.
    (Right) The resulting quotient has strictly fewer than $18$ elements, but has a pentagon and a hexagon sharing the cover relation between $1234$ and $1324$.
    It is not a framing lattice.
    \vspace{-0.75cm}}
    \label{fig:S4_non_framing_quotient}
\end{figure}

\begin{definition}
We denote $\mathdefn{(\delta_{PH}, \c F_{PH})}$ the framed digraph of \Cref{fig:PHquotient_FramedDigraph} (top left) endowed with its drawing-induced framing.
Note that this digraph has $3$ sources, $3$ sinks, and $6$ other nodes.

The \defn{PH-quotient} is the framing lattice $\framinglattice[\delta_{PH}][\c F_{PH}]$.
It is illustrated in \Cref{sfig:PH_quotient}.
\end{definition}

\begin{remark}
Even though \Cref{fig:PHquotient_FramedDigraph} (top left) seems to be planar, $(\delta_{PH}, \c F_{PH})$ is not a planar framed digraph since it has several sources and sinks.
By \Cref{thm:Planar:FramingLatticeHasOnlySquareAndHexagons}, the PH-quotient is not the framing lattice of any planar framed digraph because it contains pentagons, \eg $[1234, 1432]$.
As illustrated in \Cref{sfig:PH_quotient}, the PH-quotient is a lattice quotient of the weak order $\mathfrak{S}_4$.

The name \emph{PH-quotient} stems for it being a \emph{quotient} of the wear order containing a \emph{P}entagon and a \emph{H}exagon.
\end{remark}

\begin{proposition}\label{prop:PentagonHexagon}
Let $\scr L$ be a framing lattice, and $x\precdot u$, $x\precdot v$, and $x\precdot w$ be three cover relations.
If the interval $[x, u\vee v]$ is a pentagon, and the interval $[x, u\vee w]$ is a hexagon, then either the PH-quotient or its dual is a sub-poset of $\scr L$.
\end{proposition}

\begin{remark}
By duality, \Cref{prop:PentagonHexagon} hold by considering top-rooted pentagon $[u\wedge v, x]$ and hexagon $[u \wedge w, x]$ instead.
\end{remark}

\begin{proof}[Proof of \Cref{prop:PentagonHexagon}]
The proof will consist of two parts.
First, we use \Cref{thm:Pentagon,thm:Hexagon} to show that any framed digraph $(D, \c F)$ whose framing lattice has a pentagon and a hexagon which share a cover relation needs to contain the framed digraph $(\delta_{PH}, \c F_{PH})$ as a subgraph.
Second, we will construct a (injective and increasing) map from cliques of routes of $(\delta_{PH}, \c F_{PH})$ to cliques of routes of $(D, \c F)$.

Let $(D, \c F)$ be a framed digraph such that there are cliques of routes $\b C_x$, $\b C_u$, $\b C_v$ and $\b C_w$ where $[\b C_x, \b C_u \vee \b C_v]$ is a pentagon and $[\b C_x, \b C_u \vee \b C_w]$ is a hexagon.
Without loss of generality, we suppose that $D$ has a unique source and a unique sink.
There are two possibilities, either $\b C_x \precdot \b C_u$ is on the short side of the pentagon, or on the long side.
We start by considering that $\b C_x \precdot \b C_u$ is on the short side, and we will conclude for the long side by symmetry.

As $[\b C_x, \b C_u \vee \b C_v]$ is a pentagon, \Cref{thm:Pentagon} ensures that $(D, \c F)$ contains certain nodes and arcs, satisfying the combinatorics drawn in \Cref{fig:Pentagon} (left): we call the ``skeleton of the pentagon'' this sub-framed digraph of $(D, \c F)$.
In particular, there exist nodes $i$, $j$, $p$, $q$ and paths $I : i \rightsquigarrow j$ and $P : p \rightsquigarrow q$ satisfying the conditions of the theorem: as $\b C_x \precdot \b C_u$ is on the short side of the pentagon, we have $\b C_x \dag \b C_u = (I, \kappa_i, \kappa_j)$.
We consider that the skeleton of the pentagon satisfies \Cref{thm:Pentagon} (iii) \& (iv) instead of (iii') \& (iv'), the other case being symmetric.
We denote the objects with a prime $'$ the objects relative to the hexagon $[\b C_x, \b C_u \vee \b C_w]$, whose counterparts are denoted without a prime for the pentagon $[\b C_x, \b C_u \vee \b C_v]$.

As $\b C_x \precdot \b C_u$ is also a cover relation in the hexagon, the brick $\b C_x \dag \b C_u$ is either $(I', \kappa_{i'}, \kappa_{j'})$, or $(P', \kappa_{p'}, \kappa_{q'})$, so we get:
$(I, \kappa_{i}, \kappa_{j}) = (I', \kappa_{i'}, \kappa_{j'})$, or $(I, \kappa_{i}, \kappa_{j}) = (P', \kappa_{p'}, \kappa_{q'})$.

However the first case is impossible.
Indeed, if $\kappa_j = \kappa_{j'}$, then there is a directed path, common to the skeleton of the pentagon and the skeleton of the hexagon, that starts with the lower edge of the corner $\kappa_j$.
Let $r$ be the last node of this common directed path.
If there is a path $r\rightsquigarrow p$, then \Cref{thm:Pentagon} (iii) ensures that, at $r$, the arc of the skeleton of the hexagon is smaller than the one of the pentagon.
However, \Cref{thm:Hexagon} (iii) forbids this.
Hence, either $p$ is strictly on the path $j \rightsquigarrow r$, which contradicts the end of \Cref{thm:Hexagon} (iii); or $p' = p$ which contradicts the beginning of \Cref{thm:Hexagon} (iii).
Thus, $(I, \kappa_{i}, \kappa_{j}) = (P', \kappa_{p'}, \kappa_{q'})$, \ie the union of the skeletons of the pentagon and the hexagon forms the skeleton $\delta_{PH}$ of \Cref{fig:PHquotient_FramedDigraph} (top left).

The case where the hexagon $[\b C_x, \b C_u\vee\b C_w]$ intersects the long side of the pentagon $[\b C_x, \b C_u\vee \b C_v]$ is symmetrical:
the resulting skeleton is obtained by reading \Cref{fig:PHquotient_FramedDigraph} from right to left.

\medskip

Let $R_2, R_1$ be the exchanged routes of $\b C_x \precdot \b C_u$, let $S_2, S_1$ be the exchanged routes of $\b C_x \precdot \b C_v$, and let $Q_2, Q_1$ be the exchanged routes of $\b C_x \precdot \b C_w$.
By \Cref{thm:Pentagon,thm:Hexagon}, these routes intersect the skeleton $\delta_{PH}$ as drawn in \Cref{fig:PHquotient_FramedDigraph}.
For a route $R\in\{R_1, R_2, S_1, S_2, Q_1, Q_2\}$, we denote $s(R)$ the directed path from the source of $D$ to the first node of $R$ in $\delta_{PH}$, and $t(R)$ the directed path from the last node of $R$ in $\delta_{PH}$ to the sink of $D$.
By \Cref{thm:Pentagon,thm:Hexagon}, the bricks of the cover relations of $[\b C_x, \b C_u\vee \b C_v]$ and $[\b C_x, \b C_u\vee \b C_w]$ are contained in the skeleton $\delta_{PH}$, hence $s(R_1) = s(R_2) = s(Q_1)$, and $t(R_1) = t(Q_1) = t(Q_2)$.

We now create an injection sending each route of a clique of routes in $(\delta_{PH}, \c F_{PH})$ to a route of $D$ compatible with all the routes of $\b C_u \cap \b C_v \cap \b C_w$.
For a route $X$ of $\delta_{PH}$, there exist $R$ (resp. $R'$) in $\{R_1, R_2, S_1, S_2, Q_1, Q_2\}$ such that $X$ and $R$ (resp. $R'$) share the same source (resp. sink) in $\delta_{PH}$: let $X^{\uparrow}$ be the concatenation of $s(R)$, then $X$, then $t(R')$.
Since $(R_1, R_2, S_1, S_2, Q_1, Q_2)$ are pairwise compatible in $(D, \c F)$, it is immediate that if $(X_1, \dots, X_m)$ are pairwise compatible in $(\delta_{PH}, \c F_{PH})$, then $(X_1^\uparrow, \dots, X_m^\uparrow)$ are pairwise compatible in $(D, \c F)$.

Moreover, consider a route $X$ of $\delta_{PH}$ and any route $R_\cap\in \b C_u \cap \b C_v \cap \b C_w$.
Note that, in particular, the route $R_\cap$ is compatible with the routes $R_1, R_2, S_1, S_2, Q_1, Q_2$.
Suppose that the routes $X^\uparrow$ and $R_\cap$ have a conflict around the brick $X^\uparrow \dag R_\cap$:
if $X^\uparrow \dag R_\cap$ does not intersect $\delta_{PH}$, then $X^\uparrow \dag R_\cap$ is contained in $s(R)$ or in $t(R)$ for some $R\in\{R_1, R_2, S_1, S_2, Q_1, Q_2\}$, so $R_\cap$ and $R$ are incompatible, which is false;
if $X^\uparrow \dag R_\cap$ is contained in $\delta_{PH}$, then $X^\uparrow \dag R_\cap$ is in some $R\in\{R_1, R_2, S_1, S_2, Q_1, Q_2\}$, so $R_\cap$ and $R$ are incompatible, which is false.
Thus, $X^\uparrow \dag R_\cap$ contains in its interior the top or bottom arc of one of the source-corners or sink-corners of $(\delta_{PH}, \c F_{PH})$.
We say that a route $Y$ is \emph{above} (resp. \emph{below}) a route $Z$ if, at each common node $k$, the incoming and out-going arcs of $Y$ at $k$ are greater (resp. smaller) than those of $Z$ in the framing.
Suppose that $R_\cap$ contains in its interior the top or bottom arc of the left corner $\kappa_i$, or the top arc of the left corner $\kappa_{p'}$:
if $R_\cap$ is above (resp. below) $X^\uparrow$ before this arc, then $R_\cap$ exits the skeleton $(\delta_{PH}, \c F_{PH})$ from below (resp. from above).
This is impossible since $R_\cap$ would be incompatible with either $R_1$, or $Q_2$ or $S_1$.
Symmetrically, suppose $R_\cap$ contains in its interior the top or bottom arc of the right corner $\kappa_{q'}$, or the top arc of the right corner $\kappa_{q}$:
if $R_\cap$ is above (resp. below) $X^\uparrow$ after this arc, then $R_\cap$ enters the skeleton $(\delta_{PH}, \c F_{PH})$ from below (resp. from above).
This is impossible since $R_\cap$ would be incompatible with either $S_2$, or $S_1$ or $Q_2$.
Consequently, $R_\cap$ is compatible with $X^\uparrow$.

We have proven that for all cliques of routes $(X_1, \dots, X_m)$ of $\delta_{PH}$, the routes $(X_1^\uparrow, \dots, X_m^\uparrow)$ and the routes of $\b C_\cap$ are pairwise compatible in $(D, \c F)$.
Recall that the size of maximal cliques of routes only depend on the number of nodes and arcs of the digraph, by \Cref{thm:CliquesHaveSameCardinal}.
Thus, as $\b C_x = (R_2, S_2, Q_2)\cup \b C_\cap$ is a clique of routes of $(D, \c F)$, the following is an increasing and injective map from cliques of routes of $(\delta_{PH}, \c F_{PH})$ to cliques of routes of $(D, \c F)$:
$$(X_1, \dots, X_m) \longmapsto (X_1^\uparrow, \dots, X_m^\uparrow)\cup \b C_\cap$$
This ensures that, if $\framinglattice$ has a pentagon $[\b C_x, \b C_u\vee \b C_v]$ and a hexagon $[\b C_x, \b C_u\vee\b C_w]$ sharing a cover relation on the short side of the pentagon, then the PH-quotient is a sub-poset of $\framinglattice$.
If the pentagon and the hexagon share a cover relation on the long side of the pentagon, then $(D, \c F)$ contains the skeleton of \Cref{fig:PHquotient_FramedDigraph} read from right-to-left as a subgraph, and the rest of the reasoning is identical:
as the framing lattice of this left-to-right $(\delta_{PH}, \c F_{PH})$ is the dual of PH-quotient, this concludes the proof.
\end{proof}

We can finally answer \cite[Question 3.1]{CeballosVonBell-FramingLattice} in the negative, proving \Cref{thmC}:

\begin{corollary}\label{cor:NonFramingQuotient}
There exists a lattice quotient of $\mathfrak{S}_4 = \framinglattice[\oruga_3]$ which is not a framing lattice.
\end{corollary}

\begin{proof}
The lattice $\mathfrak{L}$ drawn in \Cref{fig:S4_non_framing_quotient} (right) is a quotient of $\mathfrak{S}_4$: its lattice congruence is depicted in \Cref{fig:S4_non_framing_quotient} (left and middle).
The lattice $\mathfrak{L}$ has a pentagon and a hexagon sharing a cover relation from its minimum to one of its atoms.
Yet, $\mathfrak{L}$ has $15$ elements, which is strictly fewer than the $18$ elements of the PH-quotient.
Consequently, $\mathfrak{L}$ does not contain the PH-quotient as a sub-poset, so by \Cref{prop:PentagonHexagon}, the lattice $\mathfrak{L}$ is not a framing lattice.
\end{proof}

\begin{question}
We have answered \cite[Question 1.6.1]{CeballosVonBell-FramingLattice} in the negative, but we may formulate a stronger version of it, which we leave open.
The same question is stated as Question 1.6.2 in \cite{CeballosVonBell-FramingLattice} since we discussed it with C. Ceballos and M. von Bell beforehand.

Recall that the \defn{doubling} of a lattice $\mathfrak{L}$ over a convex set $\mathfrak{I}\subseteq \mathfrak{L}$ (\ie if $x, y\in \mathfrak{I}$ and $x < z < y$, then $z\in \mathfrak{I}$) is the lattice whose elements are $\{(x, 0) ~;~ x \in \mathfrak{L}\}\cup\{(x, 1) ~;~ x\in \mathfrak{I}\}$ (so each element of $\mathfrak{I}$ has two copies) and ordered by the transitive closure of $(x, \varepsilon) \prec (y, \delta)$ for all $x < y$ in $\mathfrak{L}$ and $\varepsilon, \delta\in \{0, 1\}$, and $(x, 0) \prec (x, 1)$ for all $x\in \mathfrak{I}$.
If $\mathfrak{L}'$ is the doubling of $\mathfrak{L}$ over $\mathfrak{I}$, then $\mathfrak{L}$ is a lattice quotient of $\mathfrak{L}'$ given by the congruence $(x, 0) \equiv (x, 1)$ for all $x\in \mathfrak{I}$.

In \cite[Section~1.3.4]{CeballosVonBell-FramingLattice}, the authors proved that framing lattices are congruence normal, meaning that for any framing lattice $\framinglattice$ there exists a sequence of lattices $\mathfrak{L}_0, \dots, \mathfrak{L}_r$ such that $\mathfrak{L}_0$ contains a single element, $\mathfrak{L}_r = \framinglattice$, and $\mathfrak{L}_{i+1}$ is a doubling of $\mathfrak{L}_i$.

For any framing lattice $\framinglattice$, is it possible to find a sequence $\mathfrak{L}_0, \dots, \mathfrak{L}_r$ \textbf{where $\mathfrak{L}_i$ is framing lattice for all $i\in [r]$}, such that $\mathfrak{L}_0$ has a single element, $\mathfrak{L}_r = \framinglattice$, and $\mathfrak{L}_{i+1}$ is obtained as a doubling of $\mathfrak{L}_i$?
This extends the present section, since we are asking if $\framinglattice$ admits a certain well-behaved sequence of lattice quotients:
here above, we only proved that some (but not all) quotients of a framing lattice can fail to be a framing lattice, so it does not rule out the possibility of creating such a sequence of doublings.
\end{question}

%
%
%

%
%
%

%

%
%

%
%

%
%

%
%

%
%
%
%
%
%

%

%
%
%
%
%

%
%

%

%
%
%
%
%

%
%

%
%

%
%
%
%
%
%
%

%

%

%
%

%
%

%

%

%
%
%

%
%
%

%
%
%

%
%

%
%
%
%
%
%
%

%
%

%

%
%
%

%
%
%
%
%
%

%
%
%
%

%
%
%
%
%

%

%
%
%
%

%
%
%

%

%
%

%

%
%

%
%
%

%
%
%

%

%
%
%

%
%
%
%

%

%
%

%
%

%
%
%
%
%

%
%
%

%
%
%
%

%
%
%
%

%
%
%

%
%

%
%
%

%
%

%
%
%
%

%

%
%
%
%
%
%
%
%

%
%

%
%
%

%

%
%
%
%
%
%
%

%
%
